\documentclass[preprint,12pt,authoryear]{elsarticle}

\usepackage{amssymb}
\usepackage{amsmath}
\usepackage{amsthm}
\usepackage{amsfonts}
\usepackage{dsfont}
\usepackage{tikz}
\usetikzlibrary{bayesnet}
\usetikzlibrary{arrows}

\usepackage{cite}
\usepackage{graphicx}
\usepackage{xcolor}
\usepackage{hyperref}
\definecolor{darkblue}{rgb}{0,0,0.5}
\hypersetup{colorlinks=true,linkcolor=black,citecolor=darkblue,urlcolor=darkblue}
\usepackage{comment}

\usepackage{etoolbox}

\makeatletter
\patchcmd{\@setref}{\bfseries ??}{\color{red}\bfseries ??}{}{}
\makeatother

\usepackage{booktabs}
\usepackage{longtable}

\usepackage[commandnameprefix=ifneeded, defaultcolor=purple]{changes}

\newcommand{\sub}{_{s,(i,j,m)}}

\newcommand{\assnship}{x\sub}
\newcommand{\reassnship}{y\sub}
\newcommand{\keepship}{\Tilde{x}\sub}

\newcommand{\cfl}{c_{\text{flt}}}
\newcommand{\cpt}{c_{\text{pen}}}
\newcommand{\cgd}{c_{\text{gnd}}}
\newcommand{\cfls}{c_{\text{flt}, s}}
\newcommand{\cgds}{c_{\text{gnd}, s}}

\newcommand{\accptrv}{S\sub}

\begin{document}

\begin{frontmatter}

\title{A predict-then-optimize framework for commercial-humanitarian airlift assignments under operational uncertainty} %

\author[label1]{Micah M. Borrero\corref{cor1}}

\author[label2]{Shraddha Rana}

\author[label1,label3,label4]{Max Z. Li}

\affiliation[label1]{organization={Department of Aerospace Engineering, University of Michigan},
            addressline={1109 Geddes Ave.},
            city={Ann Arbor},
            postcode={48109}, 
            state={MI},
            country={USA}}

\affiliation[label2]{organization={Institut Mines-Télécom Business School},
            addressline={9 rue Charles Fourier},
            city={Évry-Courcouronnes},
            postcode={91011}, 
            country={France}}

\affiliation[label3]{organization={Department of Civil and Environmental Engineering, University of Michigan},
            addressline={1109 Geddes Ave.},
            city={Ann Arbor},
            postcode={48109}, 
            state={MI},
            country={USA}}

\affiliation[label4]{organization={Department of Industrial and Operations Engineering, University of Michigan},
            addressline={1109 Geddes Ave.},
            city={Ann Arbor},
            postcode={48109}, 
            state={MI},
            country={USA}}

\cortext[cor1]{Corresponding Author}

\noindent \begin{abstract}
Humanitarian organizations face a high degree of uncertainty in delivering aid to disaster-affected regions, particularly when relying on commercial air carriers for the middle-mile transportation. 
This uncertainty arises in part because logistics coordinators cannot directly observe the slack cargo capacity available on scheduled commercial flights, making it difficult to determine whether a given flight can accommodate a shipment on short notice.
Consequently, initially cost-effective shipment routes may ultimately prove infeasible, requiring costly reassignment through alternative air and ground transportation links.
To address this challenge, we develop a data-driven predict-then-optimize framework that
synthesizes \textit{publicly available} airline operational data with \textit{historical} humanitarian shipment records to estimate latent operational slack capacity and inform multimodal routing assignments, made by a coordinator, under air transportation capacity availability uncertainty. 
Specifically, we leverage simulation-based inference to characterize the distribution of slack capacity, accounting for latent operational constraints and the censored nature of historical shipment records. 
These estimates are then incorporated into a two-stage stochastic optimization model that selects robust initial shipment routes by balancing upfront transportation costs against the expected costs of subsequent reassignment.
Given a representative shipment scenario, the proposed framework reduces total estimated transportation costs by approximately 8\% relative to historical shipment assignments. Furthermore, when routing decisions are made without accounting for downstream recourse, the total expected costs increase by approximately 39\% compared with the proposed stochastic formulation. 
These findings demonstrate the potential benefits of our proposed framework, such that incorporating inferred capacity uncertainty into humanitarian shipment planning can reduce costs and improve operational robustness.
\end{abstract}

\begin{highlights}
\item Public aviation and humanitarian shipment data inform capacity-aware routing.
\item Simulation-based inference estimates latent air cargo capacity for humanitarian aid.
\item Stochastic optimization is used to identify robust, low-cost assignments.
\item Estimated transportation costs decrease by 8\% relative to historical assignments.
\item Ignoring downstream recourse penalties increases total expected costs by 39\%.
\end{highlights}

\begin{keyword}
Multimodal Humanitarian Logistics \sep
Predict-Then-Optimize \sep
Stochastic Optimization \sep
Simulation-Based Inference \sep
Airline Slack Capacity

\end{keyword}

\end{frontmatter}

\section{Introduction}
Vulnerable communities are increasingly exposed to natural disasters due to global climate instability~\citep{benevolenza_impact_2019}. 
Furthermore, coordinated humanitarian responses to impacted regions are often logistically complex and expensive~\citep{kovacs_identifying_2009}. Given the high cost and urgency of post-disaster response, 
humanitarian organizations must determine how to route aid through transportation networks whose capacity may be only partially observable at the time decisions are made. This challenge is particularly consequential when considering the air transportation middle-mile, where an initially promising routing may later prove to be infeasible requiring costly reassignment. 
Thus, effective planning must adequately balance the cost of strategic routing against its reliability under uncertain operational conditions.

In this work, we focus on the use of commercial air transportation within humanitarian supply chains, where access to air transport can influence both pre-disaster logistics planning and the timely delivery of relief supplies following a disaster~\citep{pettit_critical_2009, park_surface_2018}. 
Humanitarian logistics coordinators, such as Airlink and the national member organizations of Aviation Sans Frontières International~\citep{airlink_airlink_2025, asf_international_asf_2026}, consolidate shipment demand from non-governmental organizations (NGOs) and seek efficient routes through networks of commercial air and ground transport services. Air transportation can substantially accelerate delivery, but its availability depends heavily on whether a scheduled flight has sufficient payload slack to accommodate a humanitarian shipment. This slack is not directly observed by the coordinator and may vary with passenger loads, revenue generating commercial cargo, mail, aircraft operations, and other carrier-specific considerations.

Advance agreements and reserve contracts with commercial operators can reduce uncertainty throughout this critical middle mile by establishing a conditional commitment to provide service~\citep{cao_publicprivate_2025, park_surface_2018}, but cannot completely eliminate it due to inherent commercial operating constraints.
Specifically, even in cases where such agreements may exist, the available capacity for a particular shipment may differ from the nominal capacity associated with a route, or airline. 
Thus, coordinators must combine advance planning with operationally responsive assignment and rerouting decisions.

This leads to a sequential decision problem. First, a coordinator must assign each shipment to a multimodal routing, without knowing whether every selected air leg will have sufficient slack capacity to accommodate a shipment. Then, once the slack capacity is realized, recourse action must be taken to reroute infeasible assignments through alternative air and ground links. These reroutes may require the use of less direct or more costly transportation alternatives, increasing both transportation costs and delivery times. Furthermore, delays may arise from the additional planning and coordination required to arrange these alternatives.
The challenge thus becomes the robust selection of initial shipment routes that balance transportation costs against the expected costs of reassignment under uncertain capacity availability.

\section{Related Works} \label{sec:lit-rev}
Existing literature relevant to this study spans three connected areas. 
First, humanitarian transportation research examines capacity procurement and the coordination of air and ground services. Second, commercial air cargo research explains how capacity allocation and operating constraints affect shipment feasibility. 
Third, research on data-driven inference and optimization provides methods for learning from incomplete operational observations and using the resulting uncertainty estimates to support decisions. 
Together, these streams motivate examining how operational slack can be estimated and incorporated into a humanitarian shipment planning framework.

\subsection{Transportation Capacity in Humanitarian Logistics}
As emphasized by the World Food Program, emergency preparedness is of critical importance in an effective disaster response~\citep{world_food_program_emergency_2025}. 
As a result, humanitarian transportation planning must coordinate access to supplies and transportation services under uncertain response conditions. To address this, \citet{ghorbani_integration_2020} formulate a two-stage stochastic program that jointly selects suppliers and carriers in order to optimally reserve commodities and vehicles before demand is realized.
Similarly, \citet{guo_capacity_2023} apply a stochastic program to combine prepositioning with physical and production capacity reservation for subsequent procurement.
Together, these studies help to establish the value of advance resource commitments, while simultaneously addressing different forms of capacity.

Furthermore, transportation availability also significantly affects prepositioning strategies. Specifically, \citet{rothkopf_impact_2024} demonstrated this by 
incorporating transportation market capacity into inventory planning, showing that ignoring carrier capacity can significantly increase disaster response times.
Complementing this capacity perspective, \citet{park_surface_2018} examine surface and air shipment decisions under demand uncertainty. 
Their findings demonstrate the role air transportation plays when responding to uncertain humanitarian needs.

Together, these studies highlight the importance of both transportation availability and how humanitarian shipments are allocated. 
However, they do not directly address how coordinators should assign shipments when air carrier capacity is unobserved and infeasible assignments require costly recourse.
Thus, in order to address this challenge we must account for both uncertain operational slack capacity and the reassignment costs incurred when initially selected services cannot accommodate a shipment.

\subsection{Air Cargo Operations and Revenue Management}
In parallel, the airline operations research literature has developed sophisticated models for air cargo network planning, fleet assignment, and revenue management under demand uncertainty~\citep{feng_air_2015}. 
Similar to the humanitarian sector, air cargo operations operate under a high degree of uncertainty.
In this context, consistent profitability relies on the ability to accurately forecast demand, ranging from fixed allotments for large stakeholders to ad-hoc bookings from smaller players, and to efficiently allocate compatible resources and capacity~\citep{kasilingam_air_1997}. Fleet operators have taken numerous steps to reduce demand uncertainty. One such method, as described by~\citet{feng_robust_2020}, encompasses the process by which these cargo airlines will minimize slack capacity through the robust selection of freight forwarders to minimize cargo supply disruption risks. 

When examining the role humanitarian organizations play in this process, they frequently occupy a disadvantageous market position. Lacking the consistent, high-volume demand of major commercial integrators, they act as low-priority stakeholders in a system designed to maximize yield~\citep{falagara_sigala_outsourcing_2019}. As a result, commercial carriers are financially disincentivized to reserve prime capacity for humanitarian operations, as standard revenue management algorithms prioritize the predictable, high-margin freight of established corporate partners over the sporadic and cost-sensitive needs of the aid sector~\citep{wen_optimal_2020, gossler_outsourcing_2020}.

Overall, these studies primarily examine capacity allocation from the air carrier's perspective. As a result, this leaves limited guidance for humanitarian logistics coordinators who must make shipment decisions without access to carriers’ internal allocation decisions. Thus, this gap motivates an approach taken from the perspective of the coordinator, where capacity is both estimated using available operational data and incorporated into the underlying routing decision framework. 

\subsection{Data-Driven Stochastic Optimization under Uncertainty}
Uncertainty concerning available transportation capacity inherently connects shipment planning to stochastic optimization. 
In particular, two-stage stochastic programming provides an established framework for selecting initial decisions while accounting for corrective actions after uncertainty is realized~\citep{birge_introduction_2011}.
For example, \citet{powell_stochastic_2003} discussed how stochastic programming approaches can be applied to transportation and logistics problems where resource allocation decisions must account for information revealed over time.
Furthermore, this has been broadly applied to humanitarian contexts that consider transportation, resource deployment, inventory prepositioning, and shelter planning~\citep{barbarosoglu_two-stage_2004,salmeron_stochastic_2010,grass_two-stage_2016,shehadeh_stochastic_2022,grass_machine_2023}. 
Across these various applications, the resulting decisions ultimately depend on how operational uncertainty is characterized, making the estimation of uncertain inputs an integral part of the planning problem.

To estimate this uncertainty, the broader literature has explored data-driven approaches that leverage available operational information. Specifically, \citet{bertsimas_predictive_2020} developed a predict-then-optimize (PtO) framework that uses contextual data to support stochastic decisions. This framework establishes a connection between operational observations and decisions under uncertainty. 
In this work, this motivates the estimation of capacity availability from observed operational characteristics, and the incorporation of those estimates into downstream routing models. 
However, this estimation is challenged by the fact that this available capacity is latent and operational records only provide partial evidence of shipment feasibility. 

A completed shipment, for example, may indicate that sufficient capacity was available for that movement, but does not reveal the remaining capacity or whether alternative requests would have been feasible. 
Research on learning from positive and unlabeled data distinguishes observed positive outcomes from cases whose outcomes remain unknown \citep{bekker_learning_2020}. The applicability of these methods depends on the availability of unlabeled examples and assumptions governing which positive outcomes are recorded. This literature therefore highlights the importance of accounting for the observation process when using successful movements to inform shipment-feasibility estimates.

Simulation-based inference (SBI) offers an approach for connecting partial observations to latent quantities through an explicit generative model. 
When observations can be simulated but their likelihood is impractical to evaluate, neural posterior estimation can learn approximate posterior distributions over model parameters from simulated parameter--observation pairs~\citep{cranmer_frontier_2020,greenberg_automatic_2019}.

Together, these studies provide a basis for connecting data-driven estimation with decision-making through two-stage stochastic programming. However, the presented problem requires estimating latent operational slack from partial evidence of shipment feasibility. Thus, this work combines simulation-based inference with stochastic multimodal route optimization, using inferred capacity uncertainty to inform initial assignments and account for expected reassignment costs.

\section{Research Overview}

\subsection{Objective}
The existing literature on humanitarian capacity planning commonly treats transportation capacity and scenario conditions as inputs specified
a priori~\citep{guo_capacity_2023, rothkopf_impact_2024}.
However, this approach reveals a modeling disconnect. Commercial air transportation capacity used for humanitarian shipments is latent, and depends heavily on realized operational conditions.
Thus, relying on a nominal capacity definition directly may potentially over- or understate the feasible set of airlift options, producing plans that are theoretically feasible but operationally mismatched~\citep{kovacs_roadmap_2019, besiou_humanitarian_2020}.

Addressing this uncertainty requires connecting two complementary, but incomplete, data sources.
Public aviation data describe scheduled operations, payload limits, passenger activity, and transported cargo but do not directly report shipment-compatible slack capacity~\citep{bureau_of_transportation_statistics_transstats_2025}. 
Conversely, historical humanitarian records are sparse and may not record rejected requests or infeasible alternatives. 

Thus, our objective in this research is to combine these complementary data sources to estimate latent slack capacity and use the resulting uncertainty estimates to support robust multimodal humanitarian shipment routing. Specifically, we seek to develop a framework that assigns routes that balance transportation costs against the expected costs of revising said routes when selected commercial air legs cannot accommodate humanitarian shipments due to insufficient slack capacity. 

\subsection{Modeling Approach}
We develop a PtO framework for humanitarian airlift capacity planning that links latent-capacity inference with multimodal humanitarian shipment routing. The predictive component addresses the estimation of latent commercial air carrier payload slack from incomplete data sources.
We use the Bureau of Transportation Statistics T-100 dataset to provide a physically grounded estimate of nominal payload slack~\citep{bureau_of_transportation_statistics_transstats_2025}, in conjunction with historic shipment data provided by a humanitarian logistics coordinator, which provides observations of movements that were successfully completed, but not any rejected or infeasible requests that may have preceded them.

As the true slack capacity and unsuccessful shipment attempts are unobserved, we use simulation-based inference to estimate a distribution over operational capacity draw-down, representing the reduction from the nominal T-100 payload slack to the capacity available for a given humanitarian shipment.
The resulting model represents the capacity available for humanitarian shipments as a latent quantity bounded by the physical payload characteristics of observed commercial operations. Synthetic near-miss observations augment the positive-only historical shipment records, allowing the inference procedure to distinguish likely feasible shipments from requests that would exceed available slack.

We then incorporate the learned slack capacity distribution into a two-stage stochastic multimodal routing model. In the first stage, a humanitarian logistics coordinator assigns shipments to routes composed of air and ground links. In the second stage, realized capacity determines which air assignments remain feasible. Shipments that are assigned to unavailable legs are rerouted and incur additional transportation and reassignment costs. The model thus selects initial routes by accounting for both their immediate cost and downstream expected recourse.

Our integrated framework allows for the evaluation of routes according to operational robustness rather than nominal cost alone. More broadly, we demonstrate how simulation-based inference can translate incomplete and censored operational data into decision-relevant uncertainty that supports robust, low-cost humanitarian transportation assignments.

\subsection{Contributions}
We address the gaps discussed in Sec.~\ref{sec:lit-rev} by modeling the operational requirements of commercial air-carriers in tandem with the capacity needs and deployment patterns of humanitarian organizations. We develop an interpretable, data-driven PtO framework that can support robust decision-making and identify low-cost opportunities yielding outsized benefits for the humanitarian community and the crisis-affected communities they support.
Thus, the contributions of our work are two-fold:
\begin{enumerate}
    \item We tackle transportation capacity uncertainty in humanitarian logistics by applying SBI to estimate latent commercial air carrier payload slack capacity using a combination of public aviation operational data with sparse, positive-only historical humanitarian shipment records augmented by synthetic near-miss observations.
    \item We identify robust, low-cost shipment assignments by integrating these learned capacity distributions into a two-stage stochastic program to balance initial route selection against expected recourse costs, demonstrating potential cost savings relative to historical assignments.
\end{enumerate}

\section{Methods}
We consider a humanitarian logistics problem where a logistics coordinator must route aid within a given air transportation network. Passenger air carriers, or airlines,
may accept or reject a shipment in its entirety based upon internal considerations such as the cost to carry, corporate social responsibility, and available slack capacity. If the carrier rejects the request, the logistics coordinator incurs recourse action, compromising response times and degrading system robustness.
We use a predict-then-optimize approach with a two-stage stochastic program to identify shipment assignments that minimize expected cost given latent payload slack.

\subsection{Nomenclature} \label{ssec:nomenclature}

The notation used throughout the predictive and optimization components of the
proposed framework is summarized below. We reserve $f\in\mathcal{F}$ for
flight-level observations in the predictive component, $s\in\mathcal{S}$ for
humanitarian shipments, $i,j,l\in\mathcal{N}$ for transportation-network
nodes, $k\in\mathcal{K}$ for simulation draws, and $\omega\in\Omega$ for
realizations of operational slack capacity.

\renewcommand{\arraystretch}{1.15}

\begin{longtable}{@{}p{0.22\textwidth}p{0.72\textwidth}@{}}
\toprule
\textbf{Symbol} & \textbf{Description} \\
\midrule
\endfirsthead

\toprule
\textbf{Symbol} & \textbf{Description} \\
\midrule
\endhead

\multicolumn{2}{@{}l}{\textit{Sets and Indices}} \\[2pt]

$\mathcal{F}$ &
Set of flight-level observations used in the predictive slack-capacity model, indexed by $f$. \\

$\mathcal{S}$ &
Set of humanitarian shipments, indexed by $s$. \\

$\mathcal{N}$ &
Set of transportation-network nodes, indexed by $i$, $j$, and $l$. \\

$\mathcal{N}_{air}\subseteq\mathcal{N}$ &
Set of airport nodes. \\

$\mathcal{E}$ &
Set of directed transportation links $(i,j,m)$. \\

$\mathcal{E}_{air}\subseteq\mathcal{E}$ &
Set of directed air transportation links. \\

$\mathcal{E}_{gnd}\subseteq\mathcal{E}$ &
Set of directed ground transportation links, where $\mathcal{E}_{air}\cup\mathcal{E}_{gnd}=\mathcal{E}$. \\

$m$ &
Transportation mode, where $m\in\{\mathrm{air},\mathrm{gnd}\}$. \\

$\mathcal{K}$ &
Set of synthetic simulation draws used for posterior inference, indexed by $k$. \\

$\Omega$ &
Set of operational slack-capacity scenarios used in the stochastic optimization, indexed by $\omega$. \\

$\delta^+(l)$ &
Set of directed links leaving network node $l$. \\

$\delta^-(l)$ &
Set of directed links entering network node $l$. \\

$d$ &
Dimension of the flight-characteristic feature vector $u_f$. \\

\addlinespace
\multicolumn{2}{@{}l}{\textit{Shipment and Network Parameters}} \\[2pt]

$G=(\mathcal{N},\mathcal{E})$ &
Directed multimodal transportation graph with node set $\mathcal{N}$ and link set $\mathcal{E}$. \\

$O_s$ &
Origin node of shipment $s$. \\

$D_s$ &
Destination node of shipment $s$. \\

$w_s$ &
Weight of humanitarian shipment $s$. \\

$d_{i,j}$ &
Transportation distance between network nodes $i$ and $j$. \\

$\cfl$ &
Unit transportation cost associated with air movement. \\

$\cgd$ &
Unit transportation cost associated with ground movement. \\

$\cpt$ &
Penalty associated with reassigning a shipment following an infeasible initial assignment. \\

$\rho:\mathcal{F}\rightarrow\mathcal{E}_{air}$ &
Mapping from a representative flight-level observation to its corresponding directed air link, where $\rho(f)=(i,j,\mathrm{air})$. \\

\addlinespace
\multicolumn{2}{@{}l}{\textit{Candidate Paths and Network Restriction}} \\[2pt]

$\mathcal{R}^{\mathrm{feas}}_s$ &
Set of candidate loopless origin--destination paths retained for shipment $s$ under the selected path-generation procedure. \\

$\mathcal{R}^{\mathrm{feas}}_{1,s}(k_1)$ &
Set of up to $k_1$ shortest loopless paths from $O_s$ to $D_s$, ranked by total transportation distance. \\

$\mathcal{R}^{\mathrm{feas}}_{2,s}(k_2)$ &
Union of the distance-ranked and transportation-cost-ranked candidate paths for shipment $s$, using a seed limit of $k_2$ paths for each ranking. Duplicate paths are included only once. \\

$r$ &
Individual candidate path, represented by an ordered sequence of directed transportation links from $O_s$ to $D_s$. \\

$r_{a,s}$ &
Individual candidate path for shipment $s$ generated under definition $a\in\{1,2\}$, where $r_{a,s}\in\mathcal{R}^{\mathrm{feas}}_{a,s}$. \\

$|r|$ &
Number of transportation links, or hops, in path $r$. \\

$k_1$ &
Maximum number of distance-ranked candidate paths retained under the first path-generation definition. \\

$k_2$ &
Seed path limit used for each ranking under the second path-generation definition. \\

$k_{1,s}(k_2)$ &
Shipment-specific distance-ranked path limit used in the matched-count comparison, defined by $k_{1,s}(k_2) = |\mathcal{R}^{\mathrm{feas}}_{2,s}(k_2)|$. \\

\addlinespace
\multicolumn{2}{@{}l}{\textit{T-100 Capacity and Load Quantities}} \\[2pt]

$u_f$ &
Vector of observed operating characteristics associated with flight-level observation $f$. \\

$u_{\max,f}$ &
Reported nominal maximum payload capacity associated with flight-level observation $f$. \\

$u_{\mathrm{cargo},f}$ &
Reported commercial cargo load associated with flight-level observation $f$. \\

$u_{\mathrm{mail},f}$ &
Reported mail load associated with flight-level observation $f$. \\

$u_{\mathrm{pax},f}$ &
Reported passenger count associated with flight-level observation $f$. \\

$w_{\mathrm{pax},f}$ &
Estimated aggregate passenger and baggage weight associated with flight-level observation $f$. \\

$\mu_{\mathrm{pax}}$ &
Mean individual passenger weight inclusive of associated baggage. \\

$\sigma_{\mathrm{pax}}$ &
Standard deviation of individual passenger weight inclusive of associated baggage. \\

$z_f^*$ &
Realization of the nominal T-100-derived slack-capacity distribution for flight-level observation $f$. \\

$\mu_{z^*,f}$ &
Mean of the nominal slack-capacity distribution for flight-level observation $f$. \\

$\sigma^2_{z^*,f}$ &
Variance of the nominal slack-capacity distribution for flight-level observation $f$. \\

\addlinespace
\multicolumn{2}{@{}l}{\textit{Latent Operational Slack-Capacity Model}} \\[2pt]

$z_f$ &
Latent operational slack capacity associated with flight-level observation $f$. \\

$\epsilon_f$ &
Non-negative operational draw-down applied to the nominal slack-capacity realization $z_f^*$. \\

$\alpha(u_f)$ &
Shape parameter of the Gamma draw-down distribution associated with flight $f$. \\

$\beta(u_f)$ &
Rate parameter of the Gamma draw-down distribution associated with flight $f$. \\

$\psi$ &
Shared coefficient vector governing the mapping from observed flight characteristics to the Gamma draw-down parameters, where $\psi=(\psi_\alpha,\psi_\beta)$. \\

$\psi_\alpha$ &
Coefficient vector mapping $u_f$ to the Gamma shape parameter $\alpha(u_f)$. \\

$\psi_\beta$ &
Coefficient vector mapping $u_f$ to the Gamma rate parameter $\beta(u_f)$. \\

$\sigma^2$ &
Prior variance assigned to the components of $\psi$. \\

$I$ &
$2d\times2d$ identity matrix used in the multivariate Gaussian prior on $\psi$. \\

$S_{s,f}$ &
Binary flight--shipment feasibility indicator equal to one when flight $f$ has sufficient latent operational slack capacity to accommodate shipment $s$, i.e., $z_f\geq w_s$. \\

\addlinespace
\multicolumn{2}{@{}l}{\textit{Simulation-Based Inference}} \\[2pt]

$n_{\mathrm{sim}}$ &
Number of synthetic simulations used to train the neural posterior estimator. \\

$n_{\mathrm{flts}}$ &
Number of flight-level observations sampled within each synthetic simulation. \\

$x^{(k)}$ &
Pooled summary vector generated from the synthetic flight--shipment pairings produced in simulation $k$. \\

$x_o$ &
Fixed pooled summary vector constructed from the observed historical shipment data and associated synthetic near-miss observations. \\

$q_\phi(\psi\mid x)$ &
Neural approximation to the posterior distribution of $\psi$ conditioned on summary vector $x$. \\

$\phi$ &
Learned parameters of the neural posterior estimator. \\

$\psi^{(k)}$ &
Realization of the shared draw-down coefficient vector used to generate synthetic simulation $k$. \\

$x$ &
Generic pooled summary vector supplied to the neural posterior estimator; $x^{(k)}$ and $x_o$ denote its simulated and observed instances, respectively. \\

$\hat{\psi}$ &
Posterior summary of the inferred draw-down coefficients, defined in the present implementation as $\hat{\psi} = \mathbb{E}_{q_\phi}\!\left[\psi\mid x_o\right]$. \\

$w_d$ &
Scaling parameter used in constructing synthetic near-miss observations. \\

\addlinespace
\multicolumn{2}{@{}l}{\textit{Scenario-Specific Slack Capacity}} \\[2pt]

$\epsilon_f^{(\omega)}$ &
Operational draw-down realization for flight $f$ under stochastic scenario $\omega$. \\

$z_f^{*,(\omega)}$ &
Nominal T-100 slack-capacity realization for flight $f$ under scenario $\omega$. \\

$z_f^{(\omega)}$ &
Latent operational slack-capacity realization for flight $f$ under scenario $\omega$. \\

$S_{s,f}^{(\omega)}$ &
Binary feasibility realization equal to one when flight $f$ can accommodate shipment $s$ under scenario $\omega$. \\

\addlinespace
\multicolumn{2}{@{}l}{\textit{Stochastic Optimization Parameters}} \\[2pt]

$S_{s,(i,j,m)}^{(\omega)}$ &
Scenario-specific binary air-link availability parameter equal to one when link $(i,j,m)$ has sufficient operational slack capacity to accommodate shipment $s$ under scenario $\omega$, and zero otherwise. \\

$\xi^{(\omega)}$ &
Random-vector realization collecting the scenario-specific air-link availability parameters $S_{s,(i,j,m)}^{(\omega)}$. \\

$\cfls^{(\omega)}$ &
Transportation cost associated with first-stage air assignments for shipment $s$ that are not retained under scenario $\omega$. \\

$\cgds^{(\omega)}$ &
Transportation cost associated with first-stage ground assignments for shipment $s$ that are not retained under scenario $\omega$. \\

$J^*$ &
Optimal expected total cost of the two-stage stochastic routing problem, including first-stage transportation costs and expected second-stage recourse costs. \\

$Q(x,\xi^{(\omega)})$ &
Optimal second-stage recourse cost corresponding to first-stage routing $x$ under capacity realization $\xi^{(\omega)}$. \\

\addlinespace
\multicolumn{2}{@{}l}{\textit{Decision Variables}} \\[2pt]

$\assnship$ &
Binary first-stage decision variable equal to one if shipment $s$ is initially assigned to transportation link $(i,j,m)$, and zero otherwise. \\

$\keepship^{(\omega)}$ &
Binary second-stage decision variable equal to one if the initial assignment of shipment $s$ to link $(i,j,m)$ is retained under scenario $\omega$. \\

$\reassnship^{(\omega)}$ &
Non-negative second-stage decision variable representing reassignment of shipment $s$ to link $(i,j,m)$ under scenario $\omega$. \\

$h_{s,i}$ &
Continuous auxiliary node-order variable for shipment $s$ at node $i$, bounded by $0\leq h_{s,i}\leq|\mathcal{N}|-1$, used to eliminate first-stage directed cycles through MTZ constraints. \\

\addlinespace
\multicolumn{2}{@{}l}{\textit{Benchmark Quantities}} \\[2pt]

$x_{\mathrm{hist}}$ &
Fixed first-stage routing vector representing the historically observed shipment assignments, with component $x_{s,(i,j,m)}^{\mathrm{hist}}=1$ when shipment $s$ was assigned to link $(i,j,m)$, and zero otherwise. \\

$J_{\mathrm{hist}}^{eval}$ &
Optimal expected total cost when the first-stage routing is fixed to $x_{\mathrm{hist}}$. As the shipment data does not report realized recourse actions or their associated costs, this value is treated as a lower-bound benchmark for the true historical total cost. \\

\bottomrule
\end{longtable}

\renewcommand{\arraystretch}{1}

\subsection{Input Data} \label{ssec:input-data}
\begin{figure} [htb!] 
    \centering
    \includegraphics[width=\linewidth]{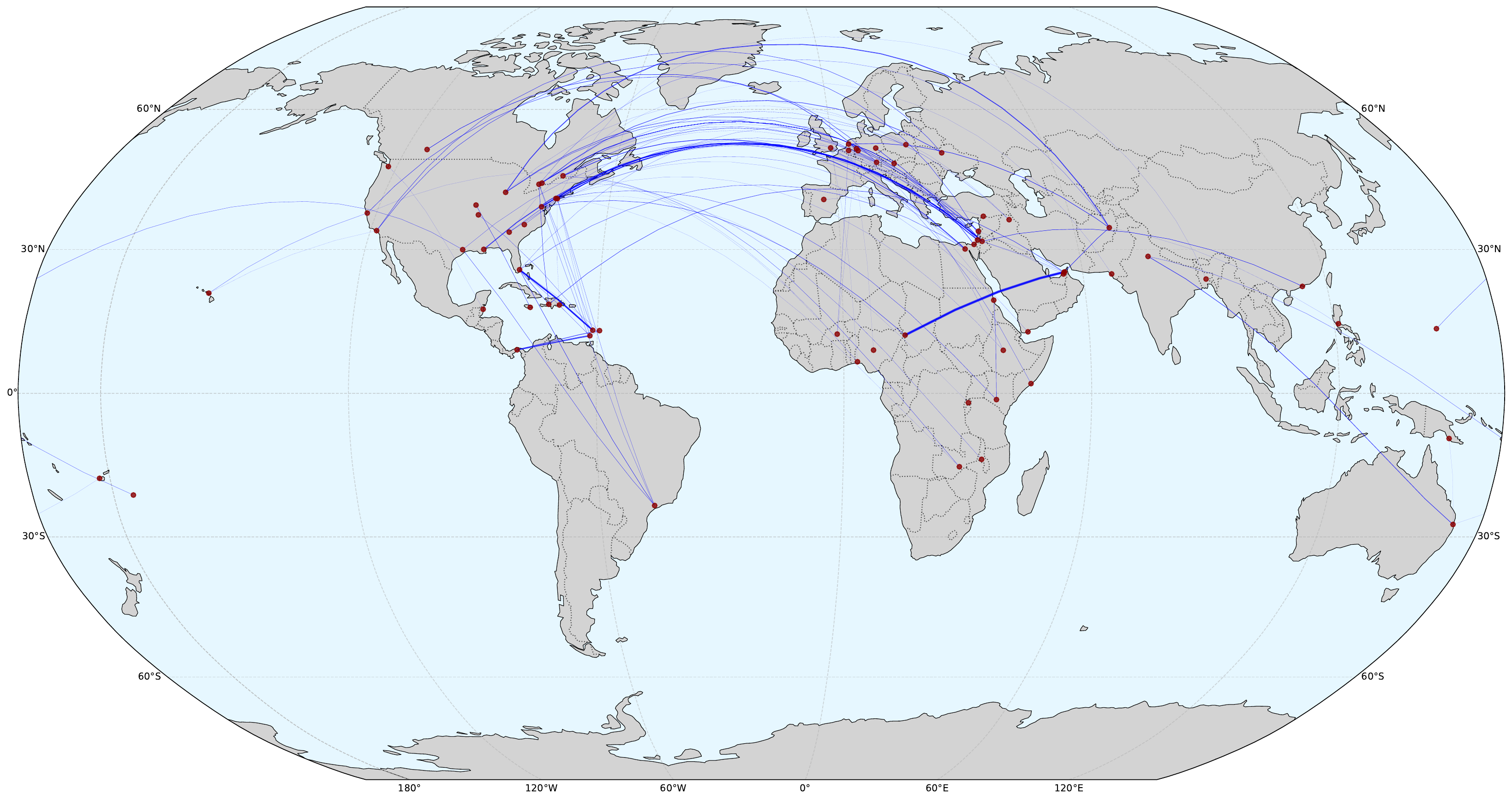}
    \caption{Sample of aid movements in 2024.}
    \label{fig:aid2024}
\end{figure}

We primarily draw from two data sources. 
The first is historical shipment-level data from a humanitarian logistics coordinator. A sample of this data from 2024 is visualized in Fig.~\ref{fig:aid2024}. This data includes shipment weight and OD routing, which we use as input variables for our prediction model.
Notably, this data only reports successfully completed shipments.
As a result, this obscures the operational implications of failed attempts. We address in greater detail, in Sec.~\ref{ssec:synth-train}, the manner by which we account for this censored aspect of the data. 

The second data source that we leverage in this methodology is the T-100 dataset from the Bureau of Transportation Statistics~\citep{bureau_of_transportation_statistics_transstats_2025}. This dataset provides a myriad of aggregated monthly airline information. We are most interested, though, in the cargo and capacity data that is reported. In the following section, Sec.~\ref{ssec:slack}, we will detail how this information is leveraged to support the underlying PtO framework.

\subsection{Initial Slack Capacity Estimation} \label{ssec:slack}
In predicting slack capacity, we aim to identify whether a given route 
will have sufficient slack capacity for a humanitarian airlift request
---by which a humanitarian organization could move supplies at minimal cost. 
From the T-100 dataset, we observe the maximum payload capacity, which includes seating capacity along with belly space for freight and mail, for a given flight, averaged over the course of a month $u_{max}$. 
We also observe the averaged cargo utilization for each flight $u_{cargo}$, number of passengers $u_{pax}$, mail $u_{mail}$. 

Using the European Union Aviation Safety Agency's 2022 Review of Standard Passenger Weights~\citep{easa_easa_2022}, we define a Normal distribution, truncated to the positive real domain, that captures the weight of the common airline passenger inclusive of potential carry-on and checked baggage.
This is modeled as:
\begin{equation}
    w_{pax} \sim \mathcal{TN}(u_{pax}\mu_{pax}, u_{pax}\sigma_{pax}^2, 0, \infty), 
\end{equation}

\noindent To calculate $\mu_{pax}$ and $\sigma_{pax}^2$, we take the sum of the parameters from each of the individual categories as represented in Tab.~\ref{tab:weight-distributions}.

\begin{table}[ht]
    \centering
    \begin{tabular}{|l|c|c|c|c|}
    \hline
    \textbf{Category} & \textbf{$\mu$ (kg)} & \textbf{$\sigma$ (kg)} & \textbf{$\mu$ (lbs)} & \textbf{$\sigma$ (lbs)} \\
    \hline
    Passenger Weight & 75.6 & 16.7 & 166.7 & 36.8 \\
    \hline
    Carry-on Luggage & 7.6 & 5.0 & 16.8 & 11.0 \\
    \hline
    Checked Luggage & 15.9 & 5.6 & 35.1 & 12.3 \\
    \hline
    \end{tabular}
    \caption{Gaussian distribution parameters and their imperial conversions for the annualized 2022 passenger and luggage weights~\citep{easa_easa_2022}.}
    \label{tab:weight-distributions}
\end{table}

Note, for the purposes of this study, we standardize to imperial units. Additionally, although the survey primarily reflects European travelers, we adopt its reported distribution parameters due to its public availability and comprehensive analysis of long-haul passenger characteristics. These findings remain broadly applicable to transatlantic travel contexts.
Specifically, while the U.S. Federal Aviation Administration no longer publishes prescribed standard average passenger weights, instead advising fleet operators to conduct independent surveys or utilize demographic data from the Centers for Disease Control and Prevention (CDC)~\citep{faa_aircraft_2019}, the adopted distributions remain nominally consistent with current CDC passenger weight baselines when combined with the FAA standard baggage estimates~\citep{cdc_national_2026}. We deem this to be sufficient as we are primarily considering these weights in sum---i.e. the combination of estimated passenger weights in addition to their baggage.

Using $w_{pax}$, we can produce a nominal estimate of the slack capacity $z_f^*$ given our inputs $u_f$, with respect to flight $f \in \mathcal{F}$, according to:
\begin{equation}
    z_f^* \mid u_f \sim \mathcal{TN}(\mu_{z^*,f}, \sigma_{z^*,f}^2, 0, \infty),
    \label{eq:slack-t100}
\end{equation}

\noindent where:
\begin{equation}
    \mu_{z^*,f} =  u_{max,f} - u_{cargo,f} - u_{mail,f} - u_{pax,f}\mu_{pax,f},
    \label{eq:mu-slack}
\end{equation}

\noindent and:
\begin{equation}
    \sigma_{z^*,f}^2 = u_{pax,f}\sigma_{pax,f}^2.
\end{equation}

\begin{figure} [htb!]
    \centering
    \includegraphics[width=\linewidth]{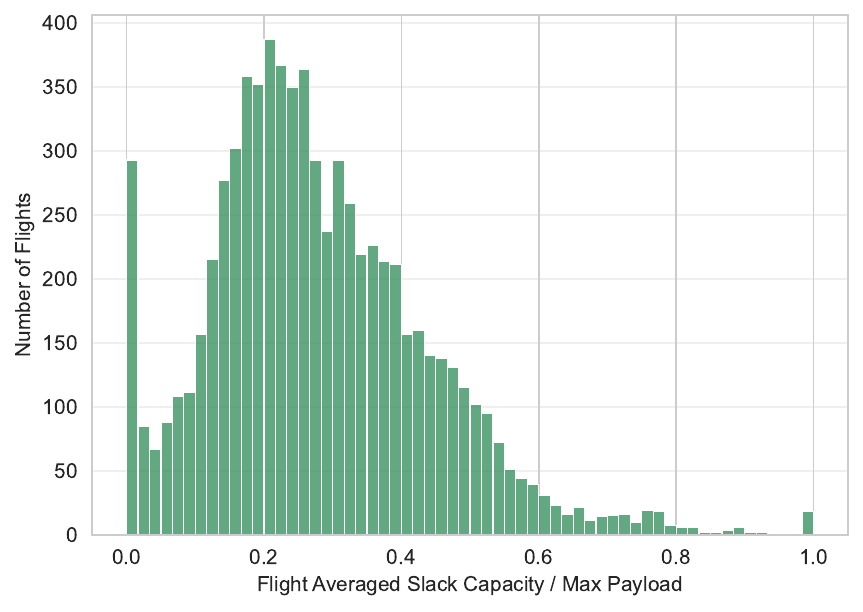}
    \caption{Distribution of estimated flight-averaged payload slack capacity from T-100, normalized by each flight’s reported maximum payload capacity. The histogram aggregates samples from flight-specific truncated normal models and expresses slack as a fraction of total payload capacity, enabling comparison across flights of different sizes. A pronounced concentration near zero and a broader peak around 0.2 indicate substantial variation in relative slack availability.}
    \label{fig:truncated-re-normalized}
\end{figure}

While this nominal estimation provides a broad picture of payload slack, we posit that it may overstate realizable capacity as it does not capture flight-specific operational constraints. In practice, payload and fuel requirements are interdependent, where additional payload increases aircraft gross weight and therefore the fuel required to complete a given flight, which in turn decreases the available excess payload capacity. As a result, the operational slack capacity is governed by a nonlinear payload–range tradeoff, together with maximum takeoff and zero-fuel weight limits, center-of-gravity constraints, runway and environmental conditions, among other various carrier-specific loading considerations~\citep{faa_aircraft_2019}.

In Fig.~\ref{fig:truncated-re-normalized}, we present a histogram of samples from the implied population distribution of slack capacity $p(z^*)$, constructed as a mixture of flight-specific truncated normal models and rescaled by each flight's reported payload capacity.
Here, we observe that the rescaled distribution is multimodal and right-skewed, with a defining spike in the bin closest to zero. This behavior arises from the interaction between the initial truncation at zero and the heterogeneity in flight-specific payload capacities. More specifically, there is a disproportionate number of flights operating with small, or even negative, mean slack capacity as implied by our model, which becomes more pronounced when rescaled according to the reported maximum physical payload. For comparison, the non-scaled form of the histogram can be seen in Fig.~\ref{fig:truncated-slack}.

Importantly, the presented model construction implicitly treats flight-level slack variables $z_f$ as independent draws. In practice, however, this assumption is unlikely to hold. Slack capacity may reflect a degree of dependence across flights due to shared operational constraints, network-wide scheduling effects, correlated demand conditions, and common environmental disruptions. Such dependencies can induce structured variation that is not captured by an independent flight-specific model and may partially explain the observed multimodality and boundary mass.

Thus, rather than relying on independently specified priors that do not account for the non-linear impacts of the operating environment, we seek to rigorously learn an approximate posterior
over the slack capacity $z = (z_1, \ldots, z_n)$, which we treat as a variable residing in the correlated latent space.

\subsection{Simulation-Based Training Structure} \label{ssec:synth-train}
As neither the T-100 nor the historical humanitarian shipment data directly observe the latent operational slack capacity, we estimate it through a simulation-based training procedure. 
As established in Sec.~\ref{ssec:slack}, the nominal slack estimate $z_f^*$ derived from T-100 is assumed to be an optimistic estimate relative to the operationally available slack cargo capacity. We thus model the difference between this nominal estimate and the latent operational slack capacity $z_f$ through a non-negative draw-down term $\epsilon_f$. 
Because both $\epsilon_f$ and $z_f$ reside within the latent space, while the historical shipment records provide only sparse, positive-only evidence of realized feasibility, we use SBI to learn the distribution governing this draw-down from synthetic realizations generated under different candidate parameter values, conditioned on the observed shipment data~\citep{cranmer_frontier_2020}.

To accomplish this, we proceed in four steps. First, we relate latent slack capacity to observed shipment feasibility. Second, we parameterize the draw-down distribution as a function of observed flight characteristics. Third, we construct a simulation-based training representation that accounts for the positive-only nature of the historical shipment data. Lastly, we infer the parameters governing the draw-down distribution and use the resulting posterior to generate slack-capacity realizations for the stochastic optimization model discussed in Sec.~\ref{ssec:desc-mod}.

\subsubsection{Shipment Feasibility}
We first relate the latent slack capacity $z_f$ to the observed feasibility of a humanitarian shipment.
For a shipment $s \in \mathcal{S}$ with weight $w_s$, we define a binary feasibility indicator $S_{s,f} \in \{0,1\}$ for flight $f$ such that:

\begin{equation}
    S_{s,f} = \mathbb{I}(z_f \ge w_s).
    \label{eq:ship-feas}
\end{equation}

\noindent Here, $S_{s,f}=1$ indicates that flight $f$ has sufficient slack capacity $z_f$ to accommodate shipment $s$. Conversely, $S_{s,f}=0$ indicates that the weight $w_s$ of shipment $s$ exceeds the available slack capacity on flight $f$. Thus, while $z_f$ is not directly observed, an observed successful shipment provides information about its value through the lower-bound relation $z_f \geq w_s$.

\subsubsection{Draw-Down Parameterization}
Having established how latent slack capacity determines shipment feasibility, we next parameterize the draw-down term $\epsilon_f$---which links the nominal T-100 estimate $z_f^*$ to the latent operational slack capacity $z_f$.

The draw-down $\epsilon_f$ captures unobserved reductions in usable capacity that arise from flight-specific and carrier-specific capacity preferences that are not represented by the nominal T-100 estimate. 
Within the proposed model, we impose:
\begin{equation}
    0 \leq z_f \leq z_f^*,
\end{equation}
\noindent such that the nominal T-100 estimate serves as a stochastic upper bound for the latent operational slack capacity.

As the reduction applied by $\epsilon_f$ is non-negative and may be right-skewed, we model draw-down as a Gamma distribution:

\begin{equation}
    \epsilon_f \sim \Gamma(\alpha(u_f), \beta(u_f)).
\end{equation}

\noindent The latent slack capacity is thus defined as:

\begin{equation}
    z_f = \max(0, z_f^* - \epsilon_f) \label{eq:truncated-slack},
\end{equation}

\noindent where $z_f^*$ denotes a realization of the nominal slack distribution defined in Eq.~\eqref{eq:slack-t100}. The truncation at zero applied by the maximization operator ensures that sufficiently large draw-downs correspond to no slack capacity rather than a negative value, which would signify an over-capacity aircraft. We assume such operating conditions to be generally absent from observed commercial service.
To enable the model to generalize to previously unobserved flights, we parameterize the draw-down distribution $\epsilon_f$ as a function of the observed flight characteristics $u_f$. Thus, $u_f$, which may include various flight-level features such as origin and destination location, is mapped to the Gamma parameters governing $\epsilon_f$ through a shared coefficient vector $\psi = (\psi_\alpha, \psi_\beta)$, such that:
\begin{align}
    \log \alpha(u_f) = \frac{u_f^\intercal \psi_\alpha}{\sqrt{d}}, \label{eq:psi-a}\\
    \log \beta(u_f) = \frac{u_f^\intercal \psi_\beta}{\sqrt{d}}, \label{eq:psi-b}
\end{align}

\noindent where $\sqrt{d}$ is the square root of the dimension of $u_f$ meant to scale both $\alpha$ and $\beta$ according to the number of input features.
The shared parameter vector $\psi$ therefore governs how the observed flight characteristics map to the shape $\alpha$ and rate $\beta$ of the flight-specific draw-down distribution.

As these mappings are not directly observed and must be inferred, we place a weakly informative multivariate Gaussian prior on the combined coefficient vector $\psi$:
\begin{equation}
    \psi \sim \mathcal{N}(0, \sigma^2 I),
    \label{eq:hyperprior}
\end{equation}
\noindent where $I$ is a $2d~\times~2d$ identity matrix accounting for the coefficients associated with both $\psi_\alpha$ and $\psi_\beta$.

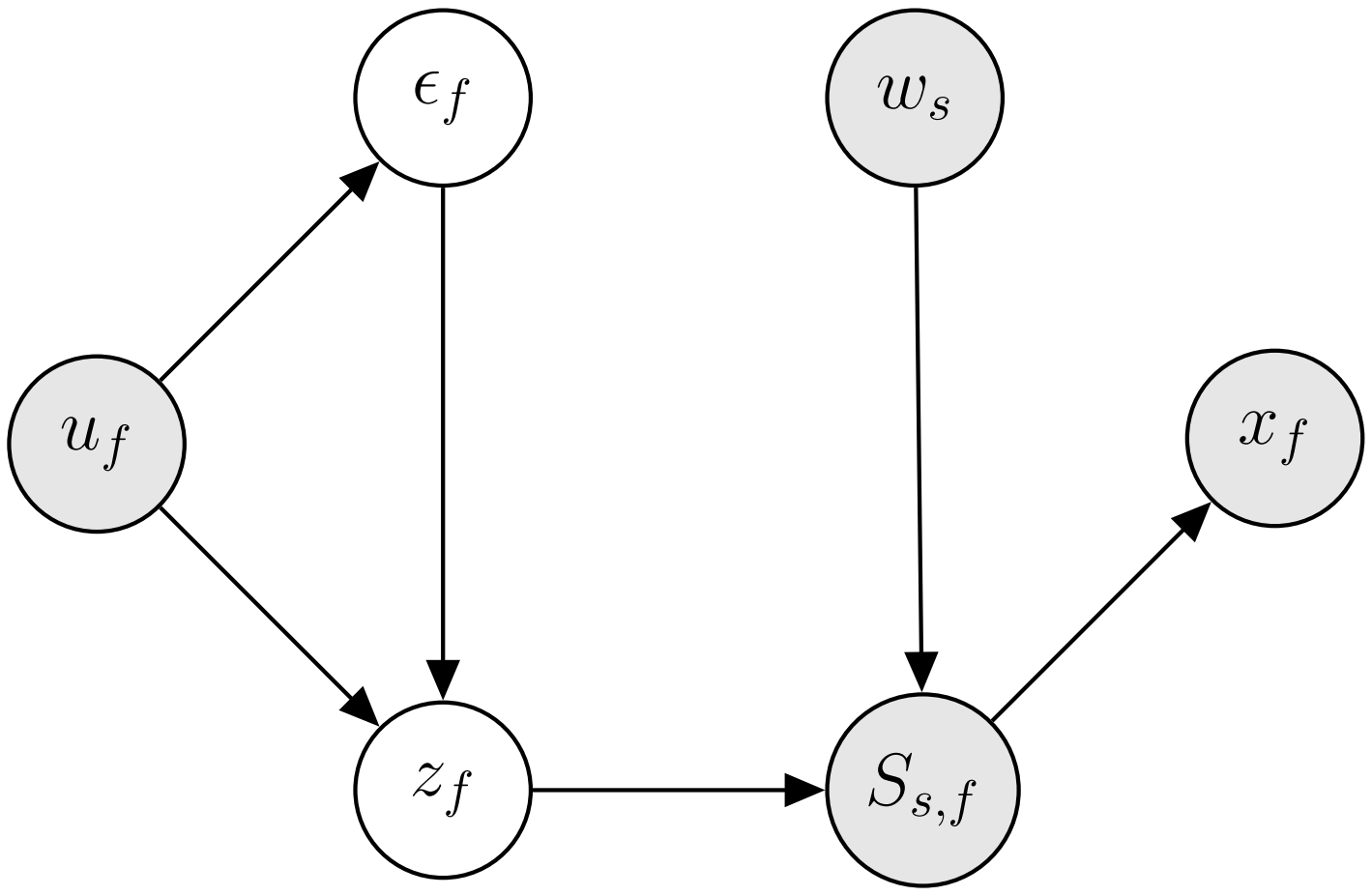
\begin{figure}[!htbp]
    \centering
    \begin{tikzpicture}[
        scale=1.0, transform shape,
        obs/.style={circle, draw, thick, minimum size=1.2cm, fill=gray!20, font=\large},
        lat/.style={circle, draw, thick, minimum size=1.2cm, fill=white, font=\large},
        plate/.style={draw, thick, rounded corners, inner sep=15pt}
    ]

    \node[obs] (U) {$u_f$};
    
    \node[lat, above right=1.5cm and 1.5cm of U] (Pi) {$\epsilon_f$};
    \node[lat, below right=1.5cm and 1.5cm of U] (Z) {$z_f$};

    \node[obs, right=2cm of Z] (S) {$S_{s,f}$}; 
    
    \node[obs, right=2cm of Pi] (W) {$w_s$};
    
    \node[obs, above right=1.5cm and 1.5cm of S] (Y) {$x_{f}$};

    \draw[->, thick] (U) -- (Pi);  %
    \draw[->, thick] (U) -- (Z);   %
    \draw[->, thick] (Pi) -- (Z);  %
    \draw[->, thick] (Z) -- (S);   %
    \draw[->, thick] (W) -- (S);   %
    \draw[->, thick] (S) -- (Y);   %

    \end{tikzpicture}
    
    \caption{Probabilistic Graphical Model (PGM) of the historical shipment assignment framework. Shaded nodes ($u_f, w_s, S_{s,f}, x_{f}$) represent aspects which may be directly observed in the data. Unshaded circles ($z_f, \epsilon_f$) represent the latent physical capacity and the exogenous noise, respectively.}
    \label{fig:pgm-mapping}
\end{figure}

The full mapping between all observed and latent variables is visualized as a Probabilistic Graphical Model in Fig.~\ref{fig:pgm-mapping}.

\subsubsection{Simulation and Observation Structure} \label{ssec:sim-obs-struct}
Having defined the parameterized draw-down model, the next challenge is to construct observations that can be used to infer the unknown coefficient vector $\psi$.
In particular, neither of the data sources described in Sec.~\ref{ssec:input-data} directly observes the operational draw-down $\epsilon_f$ or the resulting operational slack capacity $z_f$. The T-100 data provides the optimistic nominal baseline $z_f^*$, and the historical shipment data provide only sparse, positive-only observations of successful movements.
Thus, we construct a simulation-based representation in which synthetic realizations of the proposed generative model can be compared against a fixed representation of the observed shipment data $x_o$.

For a given coefficient vector $\psi$, the simulator samples a set of flights from the T-100 population. The observed characteristics $u_f$ determine the corresponding Gamma parameters through Eq.~\eqref{eq:psi-a} and Eq.~\eqref{eq:psi-b}, from which draw-downs $\epsilon_f$ and latent slack capacities $z_f$ are generated.
For each candidate shipment weight $w_s$, shipment feasibility is evaluated according to Eq.~\eqref{eq:ship-feas}, producing simulated flight--shipment pairings of the form $(u_f, w_s, S_{s,f})$.

We define a simulation as a sampled set of synthetic flight--shipment pairings generated under a given draw of the shared parameter vector $\psi$. For each simulation, we sample $n_{flts}=40$ and evaluate five candidate shipment weights per flight $f$. This produces a consistently sized set of flight--shipment pairs compatible with the representation that will be used for posterior conditioning.
As the ordering of these pairings is arbitrary, each tuple is passed through a feed-forward embedding network, with the resulting embeddings aggregated by mean pooling using permutation-invariant Deep Sets construction~\citep{zaheer_deep_2017}. This embedding and aggregation maps the variable set of flight--shipment pairs from each simulation into a single summary vector used for posterior inference.

We construct the corresponding observed representation $x_o$ from the historical shipment records. As noted in Sec.~\ref{ssec:input-data}, these data are positive-only and therefore contain no direct examples of infeasible shipment requests. To provide contrast during conditioning, we augment the observed shipments with synthetic near-miss cases. Specifically, for each real shipment, we identify the associated route's expected slack from T-100 $\mathbb{E}\left[z_f^*\right]$ across $1e3$ Monte Carlo trials. Using this value, we construct a companion row in the data of the form $\mathbb{E}\left[z_f^*\right] - w_d$ with an associated label of $S=0$ and scaling factor $w_d$.
The resulting observation matrix $x_o$ is subsequently fixed for conditioning the posterior across every training round.

\subsubsection{Posterior Inference}
With the simulation and observation representations established, we now infer the shared coefficient vector $\psi$ using SBI. Specifically, we use Sequential Neural Posterior Estimation, with the automatic proposal correction from \citet{greenberg_automatic_2019}, implemented using the open-source \texttt{sbi} package~\citep{tejero-cantero_sbi_2020}.

We perform $n_{sim}=1e5$ simulations, indexed by $k \in \mathcal{K}$. For each simulation $k$, we sample a parameter vector $\psi^{(k)}$ from the prior defined in Eq.~\eqref{eq:hyperprior} and use it to generate the corresponding set of flight--shipment pairings. These pairings are embedded and aggregated to produce a simulated summary representation $x^{(k)}$. We then use the resulting parameter--representation pairs $(\psi^{(k)}, x^{(k)})$ to train the neural density estimator $q_\phi$, which approximates the posterior distribution of $\psi$ conditioned on the summary representation $x$:
\begin{equation}
    q_\phi(\psi \mid x) \approx p(\psi \mid x).
\end{equation}

\noindent Once trained, we condition this distribution on the fixed observed representation $x_o$ constructed from the historical shipment data, yielding $q_\phi(\psi \mid x_o)$.

We summarize the learned posterior using its Monte Carlo mean: 
\begin{equation}
    \hat{\psi} = \mathbb{E}_{q_\phi}\left[\psi \mid x_o\right].
\end{equation}
\noindent The resulting estimate $\hat{\psi}=(\hat{\psi}_\alpha,\hat{\psi}_\beta)$ is substituted into Eq.~\eqref{eq:psi-a} and Eq.~\eqref{eq:psi-b} to obtain the flight-specific Gamma parameters governing the operational draw-down distribution $\epsilon_f$.

We then use this learned distribution to generate the slack-capacity realizations required by the following scenario driven stochastic optimization in Sec.~\ref{ssec:desc-mod}. For each scenario $\omega \in \Omega$, we sample:

\begin{equation}
    \epsilon_f^{(\omega)} \sim \Gamma\left(\alpha(u_f;\hat{\psi}_\alpha), \beta(u_f;\hat{\psi}_\beta)\right),
\end{equation}

\noindent and compute the corresponding latent operational slack capacity as:

\begin{equation}
    z_f^{(\omega)} = \max\left(0, z_f^{*,(\omega)} - \epsilon_f^{(\omega)}\right),
    \label{eq:real-slack-raw}
\end{equation}

\noindent where $z_f^{*,(\omega)}$ denotes a realization of the nominal T-100 slack distribution defined in Eq.~\eqref{eq:slack-t100}.

Finally, for each shipment $s$, we evaluate scenario-specific feasibility according to: \begin{equation}
    \label{eq:realize-slack}
    S_{s,f}^{(\omega)} = \mathbb{I}\left( z_f^{(\omega)} \geq w_s \right). 
\end{equation}

These feasibility realizations provide the interface between the predictive and optimization components of the framework, defining the scenario-dependent flight availability used by the stochastic optimization model in Sec.~\ref{ssec:desc-mod}.

\subsection{Decision Model} \label{ssec:desc-mod}
We formulate the humanitarian shipment assignment problem as a two-stage stochastic multimodal network flow model. The transportation network is represented by a directed graph $\mathcal{G}=(\mathcal{N},\mathcal{E})$, where $\mathcal{N}$ denotes the set of transportation nodes and $\mathcal{E}$ denotes the set of directed transportation links.

In the first stage, the humanitarian logistics coordinator selects an initial multimodal routing for each shipment before the operational slack capacity of the selected air links is realized. In the second stage, realized slack capacity determines which initial air assignments remain feasible. Assignments associated with insufficient slack capacity must subsequently be revised through alternative air and ground links. The coordinator therefore seeks to minimize the transportation cost of the initial routing together with the expected cost of any required recourse.

For the present implementation, the T-100 preprocessing produces one representative, or typical, air-service observation $f \in \mathcal{F}$ for each directed airport pair $(i,j)$. We define a mapping such that $\rho(f) = (i, j, m) \in \mathcal{E}_{air}$, where $i$ and $j$ reflect the representative flight $f$'s origin and destination, respectively. The scenario-specific feasibility is then assigned to its corresponding air link according to Eq.~\eqref{eq:realize-slack} where:
\begin{equation}
    S_{s, (i,j,m)}^{(\omega)} = S_{s, \rho(f)}^{(\omega)} = S_{s,f}^{(\omega)}.
\end{equation}

\noindent We consolidate these observations such that each air link reflects \textit{typical} service to ensure that the decision network remains computationally tractable. We acknowledge that, in practice, multiple carriers may operate between a given airport pair and discuss this further in Sec.~\ref{sec:conclude}. 

\subsubsection{Decision Variables}
As initially defined in Sec.~\ref{ssec:nomenclature}, we consider the following decision variables in our optimization formulation.

\paragraph{Initial Shipment Routing}

The first-stage routing decision is represented by:

\begin{equation}
    \assnship \in \{0,1\},
\end{equation}

\noindent where $\assnship=1$ indicates that shipment $s$ is initially assigned to link $(i,j,m)$.

\paragraph{Scenario-Dependent Retention and Reassignment}

Following the realization of slack capacity, we introduce the second-stage variables:

\begin{align}
    \keepship^{(\omega)} &\in \{0,1\},\\
    \reassnship^{(\omega)} &\geq 0,
\end{align}

\noindent where $\keepship^{(\omega)}=1$ indicates that the initial assignment of shipment $s$ to link $(i,j,m)$ is retained under scenario $\omega$, while $\reassnship^{(\omega)}$ represents a replacement assignment selected during recourse.

\subsubsection{Initial Routing Cost and Expected Recourse Exposure} \label{ssec:stage-one}

The first-stage problem determines the initial multimodal routing for each shipment. The model minimizes the transportation cost of these assignments together with the expected cost of subsequent recourse: 

\allowdisplaybreaks
\begin{subequations}
\begin{align}
    J^* = \min_{x} \quad &
    \begin{aligned} [t]
        &\sum_{s\in S}
        \Bigg(
        \sum_{(i,j,m)\in\mathcal{E}_{air}}
        \cfl w_s d_{i,j}\assnship \\
        &\qquad\qquad+
        \sum_{(i,j,m)\in\mathcal{E}_{gnd}}
        \cgd w_s d_{i,j}\assnship
        \Bigg)
        +
        \mathbb{E}_{\xi}
        \left[
            Q(x,\xi)
        \right],
    \end{aligned}
    \label{eq:obj_func}
\end{align}

\paragraph{End-to-End Shipment Flow Conservation}

Each shipment must form a continuous unit flow from its origin to its destination:

\begin{align}
    \begin{aligned}
        &\sum_{(l,j,m)\in\delta^+(l)}
        x_{s,(l,j,m)}
        -
        \sum_{(i,l,m)\in\delta^-(l)}
        x_{s,(i,l,m)}
        =
        \begin{cases}
            1,  & l=O_s\\
            -1, & l=D_s\\
            0,  & \text{otherwise}
        \end{cases}
        \\
        &\qquad\forall s\in S,\;
        \forall l\in\mathcal{N}.
    \end{aligned}
    \label{eq:flow-init-constr}
\end{align}

\paragraph{Miller–Tucker–Zemlin Subtour Elimination}
To prevent the formation of first-stage cycles, we introduce continuous node-order variables $h_{s,i}\in[0,|\mathcal{N}|-1]$ and require the order to increase along each selected link:

\begin{align}
    h_{s,j}
    &\geq h_{s,i}+1
    -|\mathcal{N}|\left(1-\assnship\right)
    \nonumber\\
    &\qquad
    \forall s\in S,\;
    (i,j,m)\in\mathcal{E}.
    \label{eq:mtz-order}
\end{align}

\paragraph{Enforcement of Valid First- and Last-Mile Airport Access}

For shipments whose origin is not an airport, an initial ground connection to airport $i$ must correspond to a selected air link departing that airport:

\begin{align}
    x_{s,(O_s,i,\text{gnd})}
    &=
    \sum_{j:(i,j,\text{air})\in\mathcal{E}_{air}}
    x_{s,(i,j,\text{air})}
    \nonumber\\
    &\hspace{3cm}
    \forall s\in S,\;
    O_s\notin\mathcal{N}_{air},\;
    i\in\mathcal{N}_{air}.
    \label{eq:first-leg}
\end{align}

Similarly, when the destination is not an airport, the selected ground connection from airport $j$ must correspond to an air link arriving at that airport:

\begin{align}
    x_{s,(j,D_s,\text{gnd})}
    &=
    \sum_{i:(i,j,\text{air})\in\mathcal{E}_{air}}
    x_{s,(i,j,\text{air})}
    \nonumber\\
    &\hspace{3cm}
    \forall s\in S,\;
    D_s\notin\mathcal{N}_{air},\;
    j\in\mathcal{N}_{air}.
    \label{eq:last-leg}
\end{align}

\paragraph{First-Stage Variable Domain}

\begin{align}
    \assnship &\in \{0,1\}
    &&
    \forall s\in S,\;
    (i,j,m)\in\mathcal{E},\\
    h_{s,i} &\in [0,|\mathcal{N}|-1]
    &&
    \forall s\in S,\;
    i\in\mathcal{N}.
\end{align}

\end{subequations}

Constraint~\eqref{eq:flow-init-constr} enforces conservation of each shipment throughout the multimodal network. Constraint~\eqref{eq:mtz-order} eliminates first-stage directed cycles by requiring node order to increase along each selected link. Constraints~\eqref{eq:first-leg} and \eqref{eq:last-leg} additionally restrict first- and last-mile ground connections to airport nodes associated with the selected air routing. These constraints prevent indirect ground-only detours between the shipment endpoint and the air transportation network.

\subsubsection{Scenario-Dependent Recourse and Shipment Reassignment} \label{ssec:stage-two}

The term $\mathbb{E}_{\xi}[Q(x,\xi)]$ in Eq.~\eqref{eq:obj_func} represents the expected cost of recourse following realization of the uncertain operational slack capacity. For a given scenario $\omega\in\Omega$, an initially selected air assignment may only be retained if the realized slack capacity is sufficient to accommodate the associated shipment. Otherwise, the coordinator must select a replacement routing.

Because the transportation cost of the initial route has already been included in the first-stage objective, any portion of that route abandoned during recourse must be credited back to avoid double counting.

\paragraph{Recovery of Costs from Unused Initial Assignments}

For shipment $s$, we define the cost of unused first-stage air and ground assignments under scenario $\omega$ as:

\begin{align}
    \cfls^{(\omega)}
    &=
    \sum_{(i,j,m)\in\mathcal{E}_{air}}
    \cfl w_s d_{i,j}
    \left(
        \assnship-\keepship^{(\omega)}
    \right),
    \label{eq:unused-air}
    \\
    \cgds^{(\omega)}
    &=
    \sum_{(i,j,m)\in\mathcal{E}_{gnd}}
    \cgd w_s d_{i,j}
    \left(
        \assnship-\keepship^{(\omega)}
    \right).
    \label{eq:unused-gnd}
\end{align}

These terms credit the transportation costs associated with initial assignments that are no longer retained in the realized routing.

\paragraph{Recourse Cost of Reassignment Under Realized Capacity}

For each scenario $\omega$, the second-stage problem minimizes the cost of replacement transportation together with the reassignment penalty $\cpt$, less the credited costs of unused first-stage assignments:

\begin{subequations}
\begin{align}
    Q(x,\xi^{(\omega)})
    =
    \min_{\tilde{x}^{(\omega)},y^{(\omega)}} \quad &
    \begin{aligned} [t]
        \sum_{s\in S}
        \Bigg(
        &\sum_{(i,j,m)\in\mathcal{E}_{air}}
        \reassnship^{(\omega)}
        \left(
            w_s d_{i,j}\cfl+\cpt
        \right)
        \\
        &+
        \sum_{(i,j,m)\in\mathcal{E}_{gnd}}
        \reassnship^{(\omega)}
        \left(
            w_s d_{i,j}\cgd+\cpt
        \right)
        \\
        &-
        \cfls^{(\omega)}
        -
        \cgds^{(\omega)}
        \Bigg).
    \end{aligned}
    \label{eq:recourse}
\end{align}

\paragraph{Preservation of Shipment Continuity After Recourse}

The combination of retained and reassigned links must continue to form a complete path between the shipment origin $O_s$ and destination $D_s$:

\begin{align}
    \begin{aligned}
        &\sum_{(l,j,m)\in\delta^+(l)}
        \left(
            \Tilde{x}_{s,(l,j,m)}^{(\omega)}
            +
            y_{s,(l,j,m)}^{(\omega)}
        \right)
        \\
        &\qquad\qquad
        -
        \sum_{(i,l,m)\in\delta^-(l)}
        \left(
            \Tilde{x}_{s,(i,l,m)}^{(\omega)}
            +
            y_{s,(i,l,m)}^{(\omega)}
        \right)
         =
        \begin{cases}
            1,  & l=O_s\\
            -1, & l=D_s\\
            0,  & \text{otherwise}
        \end{cases}
        \\
        &\qquad\forall s\in S,\;
        \forall l\in\mathcal{N}.
    \end{aligned}
    \label{eq:flow2}
\end{align}

\paragraph{Capacity-Dependent Retention of Initial Air Assignments}

An initially selected air link can be retained only if the realized slack-capacity scenario indicates that the link can accommodate shipment $s$:

\begin{align}
    \keepship^{(\omega)}
    &=
    \assnship
    \accptrv^{(\omega)}
    &&
    \forall s\in S,\;
    (i,j,m)\in\mathcal{E}_{air}.
    \label{eq:accept}
\end{align}

This constraint provides the direct interface between the learned slack-capacity model and the second-stage recourse problem.

\paragraph{Conditional Retention of Initial Ground Assignments}

Unlike air links, ground links are not directly subject to the stochastic slack-capacity realization. However, a ground link may only be retained if it was selected in the initial routing:

\begin{align}
    \keepship^{(\omega)}
    &\leq
    \assnship
    &&
    \forall s\in S,\;
    (i,j,m)\in\mathcal{E}_{gnd}.
    \label{eq:retention}
\end{align}

\paragraph{Mutual Exclusivity of Retained and Reassigned Links}

A link cannot simultaneously serve as both a retained initial assignment and a replacement assignment for the same shipment:

\begin{align}
    \Tilde{x}_{s,(i,j,m)}^{(\omega)}
    +
    \reassnship^{(\omega)}
    &\leq 1
    &&
    \forall s\in S,\;
    (i,j,m)\in\mathcal{E}.
    \label{eq:exclusive}
\end{align}

\paragraph{Maintenance of Valid Airport Access After Rerouting}

For shipments originating outside the airport network, the ground connection selected after recourse must remain consistent with the resulting air assignment:

\begin{align}
    \begin{aligned} [t]
        &\Tilde{x}_{s,(O_s,i,\text{gnd})}^{(\omega)}
        +
        y_{s,(O_s,i,\text{gnd})}^{(\omega)} =
        \sum_{j:(i,j,\text{air})\in\mathcal{E}_{air}}
        \left(
            \Tilde{x}_{s,(i,j,\text{air})}^{(\omega)}
            +
            y_{s,(i,j,\text{air})}^{(\omega)}
        \right)\\
        & \qquad \forall s\in S,\;
        O_s\notin\mathcal{N}_{air},\;
        i\in\mathcal{N}_{air}.
    \end{aligned}
    \label{eq:second-first-leg}
\end{align}

Likewise, the final ground connection must correspond to the airport at which the realized air routing terminates:

\begin{align}
    \begin{aligned}
        &\Tilde{x}_{s,(j,D_s,\text{gnd})}^{(\omega)}
        +
        y_{s,(j,D_s,\text{gnd})}^{(\omega)} =
        \sum_{i:(i,j,\text{air})\in\mathcal{E}_{air}}
        \left(
            \Tilde{x}_{s,(i,j,\text{air})}^{(\omega)}
            +
            y_{s,(i,j,\text{air})}^{(\omega)}
        \right)
        \\
        & \qquad \forall s\in S,\;
        D_s\notin\mathcal{N}_{air},\;
        j\in\mathcal{N}_{air}.
    \end{aligned}
    \label{eq:second-last-leg}
\end{align}

\paragraph{Second-Stage Variable Domains}

\begin{align}
    \reassnship^{(\omega)}
    &\geq 0
    &&
    \forall s\in S,\;
    (i,j,m)\in\mathcal{E},
    \\
    \keepship^{(\omega)}
    &\in\{0,1\}
    &&
    \forall s\in S,\;
    (i,j,m)\in\mathcal{E},
    \\
    \accptrv^{(\omega)}
    &\in\{0,1\}
    &&
    \forall s\in S,\;
    (i,j,m)\in\mathcal{E}_{air}.
\end{align}

\end{subequations}

Constraint~\eqref{eq:flow2} preserves shipment continuity following recourse, allowing infeasible portions of the initial route to be replaced while maintaining a complete origin--destination path. Constraint~\eqref{eq:accept} determines whether each initially selected air link can be retained under the realized operational slack capacity, while Constr.~\eqref{eq:retention} restricts retained ground links to those included in the initial assignment. Constraint~\eqref{eq:exclusive} prevents a link from being simultaneously retained and reassigned. Finally, Constrs.~\eqref{eq:second-first-leg} and \eqref{eq:second-last-leg} maintain valid first- and last-mile connectivity when the air routing changes during recourse.

\section{Results and Discussion}
Using data from January 2022 through July 2025, we evaluate how integrating learned latent airlift capacity into stochastic routing decisions can improve humanitarian shipment planning. In Secs.~\ref{ssec:baseline} and \ref{ssec:net-preproc}, we establish a historical assignment benchmark and candidate route sets. In Sec.~\ref{ssec:sensitivity}, we show that expanding these candidate sets yields diminishing returns, while cost and penalty variation changes individual routes without substantially altering the aggregate modal structure. Finally, in Sec.~\ref{ssec:myopic}, we show that our integrated stochastic framework reduces estimated total costs by approximately 8\% relative to historical assignments and 28\% relative to unrestricted routing that ignores downstream recourse.

The SBI training procedure described in Sec.~\ref{ssec:synth-train} was implemented using the \texttt{sbi} package version 0.27, and executed on
the University of Michigan Great Lakes high-performance computing cluster~\citep{university_of_michigan_advanced_research_computing_university_2026}.
Each training job was allocated one NVIDIA Tesla V100 GPU, four Intel Xeon Gold 6148 CPU cores @ 2.40 GHz, and 24~GB of memory. 
The stochastic optimization experiments were conducted separately using Gurobi version 12.0 on an Intel Core i7-7700 CPU @ 3.60 GHz, with the solver restricted to a single computational thread~\citep{gurobi_optimization_gurobi_2026}. We analyze the resulting routing and assignment decisions and their sensitivity to key cost and penalty parameters.

\subsection{Solution Method}
To resolve our stochastic optimization formulation, we leverage sample average approximation (SAA)~\citep{kleywegt_sample_2002}. As SAA is fundamentally a Monte Carlo simulation–based approach, our implementation introduces the index $\omega$ to the second stage variables. We draw $|\Omega| = 100$ scenario realizations of slack availability as defined by Eq.~\eqref{eq:real-slack-raw}. These realizations are passed into the second-stage of our optimization model, as described in Sec.~\ref{ssec:stage-two}. The expected second-stage cost is approximated by averaging the objective values across all $\Omega$ scenarios, which allows us to robustly determine the optimal first-stage decisions that minimize cost across a wide range of potential realizations.

\subsection{Baseline} \label{ssec:baseline}
To establish the baseline conditions for our analysis, we perform a series of filtering steps to standardize our comparisons. Specifically, we first select historical shipments such that the origin and destination airport pairs appear in the T-100 flight data. This is done as our approach to estimate the prior for the slack capacity relies on the existence of the route in the T-100 data. 

\begin{table}[ht]
    \centering
    \begin{tabular}{|c|c|l|}
    \hline
    \textbf{Quantity} & \textbf{Value} & \textbf{Description} \\
    \hline
    $\cfl$ & 1.54 & Cost of air cargo per ton-mile \\
    \hline
    $\cgd$ & 0.27 & Cost of ground transportation per ton-mile \\
    \hline
    $\cpt$ & 100.0 & Penalty due to insufficient slack capacity \\
    \hline
    $J_{hist}^{eval}$ & \$2.9\,M& Model objective value given $x_{hist}$\\
    \hline
    \end{tabular}
    \caption{Baseline cost parameters and the historical routing benchmark, standardized to USD.}
    \label{tab:baseline-costs}
\end{table}

We define the baseline cost parameters using data from the BTS National Transportation Statistics (NTS)~\citep{bureau_of_transportation_statistics_national_2019}. We specifically select the values from 2022 as data for subsequent years are not presently reported. The direct costs per ton-mile for air cargo and ground transportation are directly extracted from NTS and are reflected in Tab.~\ref{tab:baseline-costs}. 
Unlike the transportation cost parameters, the penalty cost $\cpt$ is not directly calibrated to observed data. We therefore specify its baseline value as a modeling assumption representing the qualitative costs of reassigning a shipment. Along with the other cost parameters, $\cpt$ is varied in the sensitivity analysis to assess how these assumptions affect routing decisions and total costs.

We also establish an empirical baseline optimization result with respect to the historical shipment data. Specifically, we estimate the equivalent cost, given the baseline cost values, of the historical shipment routing $x_{hist}$. As noted in Sec.~\ref{ssec:nomenclature}, this does not include any recourse as whether a shipment was reassigned, or rerouted, is not reported in the data.

\subsection{Network Pre-Processing} \label{ssec:net-preproc}
We model the transportation network using the T-100 data described in Sec.~\ref{ssec:input-data}. Specifically, we define each airport as a node in $\mathcal{N}_{air}$ and include a directed edge $(i,j,air) \in \mathcal{E}_{air}$ whenever service is observed between airports $i$ and $j$. As mentioned previously, carrier-specific observations serving the same OD pair are consolidated into \textit{typical} service for the purposes of this decision model. 

To construct the ground portion of the network $\mathcal{E}_{gnd}$, we leverage the available shipment data. Specifically, for shipments with a reported first- and last-mile movement, we introduce a corresponding non-airport endpoint and identify candidate airport connections within a maximum ground-service radius of 500 miles. We calculate the ground travel distances for these pairs using the Open Source Routing Machine (OSRM)~\citep{huber_calculate_2016}, and only keep those for which there exists a feasible driving route. The resulting ground connections define $\mathcal{E}_{gnd}$.

To account for a potentially large recourse formulation, we restrict the feasible set of routes that can be analyzed by our model. 
Specifically, we define the set of feasible paths with respect to each shipment $s$
as the $k$ shortest loopless paths between $O_s$ and $D_s$ using Yen's algorithm~\citep{yen_finding_1971, kirov_optimized_2018}. 
As the objective function defined in Eq.~\eqref{eq:obj_func} minimizes overall cost with respect to distance, shipment weight, and mode cost, we explore two definitions of shortest feasible path. The first is defined according to the total length, or distance, of the edges in a given path. We define the paths identified under this first definition as $r_{1,s} \in \mathcal{R}_{1}^{feas}$, where $k_1 = |r_{1,s}|$.
The second draws on both the structure observed in Eq.~\eqref{eq:obj_func} and the varied parameters in the sensitivity analysis explored in the following Sec.~\ref{ssec:sensitivity}. Specifically, this second feasible set is defined as the union of the $k_2$ shortest paths with respect to shipment weight, mode cost, and distance along with the $k_2$ shortest paths strictly with respect to distance. The paths identified by this second definition are represented by $r_{2,s} \in \mathcal{R}_2^{feas}$. Note, if $k_1 < k_2$, then $\mathcal{R}_1^{feas} \subset \mathcal{R}_2^{feas}$.

\subsection{Sensitivity Analysis} \label{ssec:sensitivity}
Due to the structure of our PtO framework, we segment our sensitivity analysis into three components. First, we address the challenge raised in Sec.~\ref{ssec:net-preproc} to understand how the value of $k$ impacts the optimization result, with the goal of identifying a value of $k$ that adequately trades link enumeration for route optimality. Second, we explore the impacts of varying the cost parameters defined in Tab.~\ref{tab:baseline-costs}. This is done to understand how the high-level routing decisions may vary, such as the number of shipment legs and their associated modes, with respect to cost. Lastly, the third component concerns the augmented negatives in the inference pipeline described in Sec.~\ref{ssec:sim-obs-struct}, to understand how varying the value of $w_d$ impacts the learned posterior and, thus, the optimization results. For concision, we focus here on the first and second components, with analysis concerning the third layer detailed in~\ref{app:aug-sense}.

\subsubsection{Feasible Path Variation}

\begin{figure} [htb!]
    \centering
    \includegraphics[width=\linewidth]{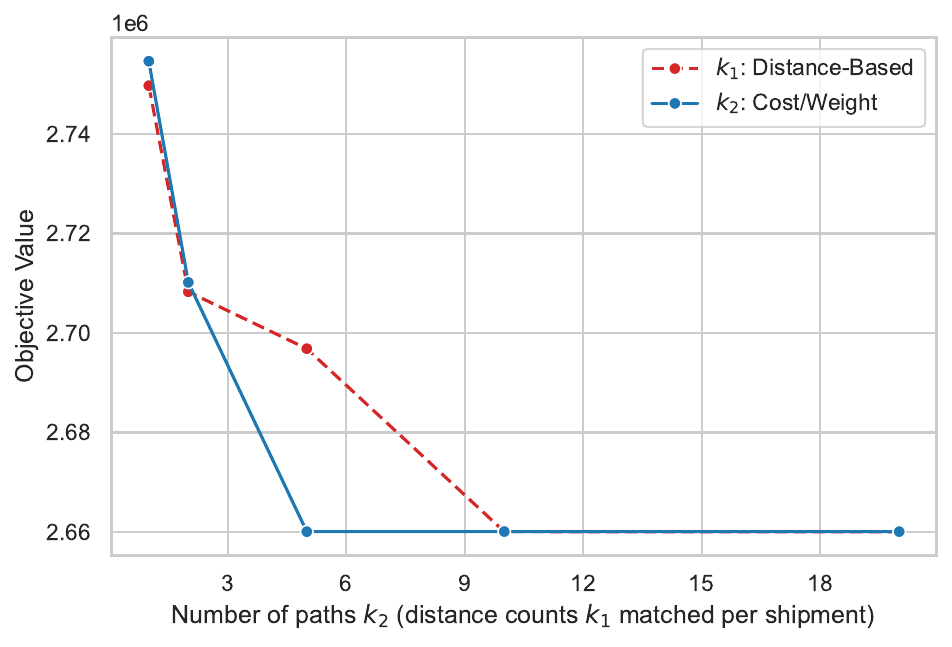}
    \caption{Objective value versus $k_2$ for distance-based routes and the union of distance-based and cost-based routes, with candidate route counts matched per shipment. Under baseline parameters, objective values decrease as $k_2$ increases and converge around $k_2=10$, with negligible improvement thereafter.}
    \label{fig:k-obj}
\end{figure}

To understand how the value of $k$ impacts the optimization results, we conduct a brief  analysis using the baseline parameters defined in Tab.~\ref{tab:baseline-costs} with respect to $k$. 
As $k_2$ in the second definition, described in Sec.~\ref{ssec:net-preproc}, creates a higher total number of route options per shipment due to the union, we set $k_1$ for the first definition equal to the total number of routes created by $k_2$ for each shipment, such that $k_{1,s}(k_{2}) = |\mathcal{R}_{2,s}^{feas}(k_2)|$. 
Thus, in this analysis, $k_1$ depends on both the shipment and the value of $k_2$. This is done to ensure a level comparison between the two definitions with respect to route options available to the optimization solver. A comparison of the resulting feasible routes is provided in \ref{app:map}.

With respect to the objective value, we observe an overall $3\%$ reduction as $k$ initially increases before plateauing at approximately $k_2=10$, as seen in Fig.~\ref{fig:k-obj}. Interpreting these results, given the baseline parameters defined in Tab.~\ref{tab:baseline-costs}, the model inherently selects the shortest distance based paths regardless of the shortest cost-weighted paths available to it. We also define a generalized value for $k$ in subsequent analysis. Specifically, we select $k_2=10$. While we have only observed a lower bound with respect to the baseline cost parameters here, we assume that further increases in the value of $k_2$ would yield negligible improvements given that, over the range that has already been examined, the underlying improvement in the objective result was marginal.

\subsubsection{Cost Variation}
With respect to the variation of the cost parameters, the number of assigned shipment legs and their distribution between mode types did not change, while individual route assignments did vary. 
This consistency may partly reflect the first- and last-mile constraints described in Sec.~\ref{ssec:desc-mod}, which require direct connections between non-airport shipment origins or destinations and an airport.

\begin{figure} [hbt!]
    \centering
    \includegraphics[width=\linewidth]{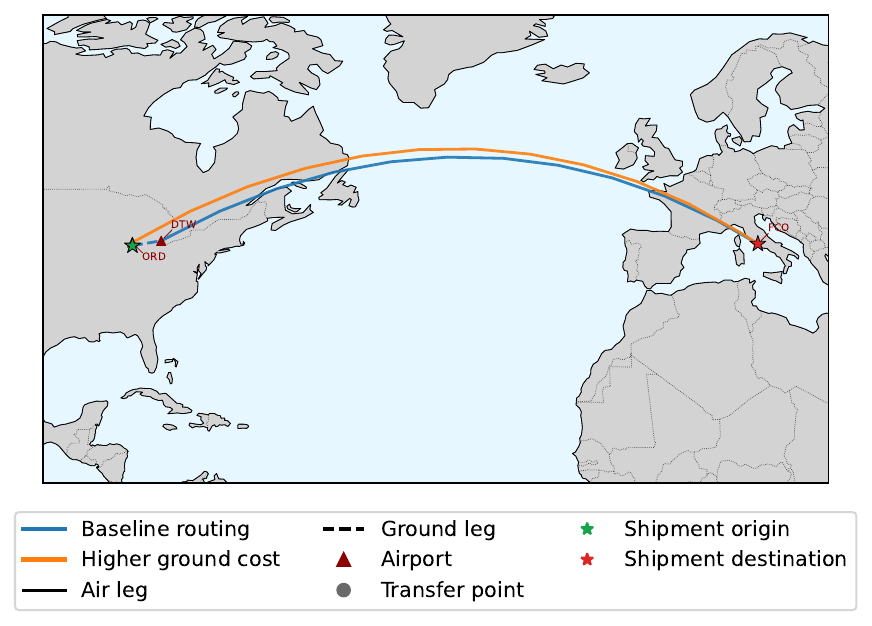}
    \caption{First-stage routing(s) for a shipment originating in the Midwestern United States with a destination in Southern Europe. The route assignment given the baseline cost parameters defined in Tab.~\ref{tab:baseline-costs} is shown in blue and the route assignment for a selection when the ground transportation costs are increased is shown in orange.}
    \label{fig:cost-vary-map}
\end{figure}

Figure~\ref{fig:cost-vary-map} illustrates this distinction for a shipment originating in the Midwestern United States with a destination in Southern Europe. As ground transportation costs increase, the model routes the shipment through an airport closer to the point of origin while maintaining the same total number of assigned shipment legs. This shows how ground transportation costs influence both airport access and the selected air connection, demonstrating how the model adjusts the complete multimodal route within a consistent routing structure.

\begin{figure} [htb!]
    \centering
    \includegraphics[width=\linewidth]{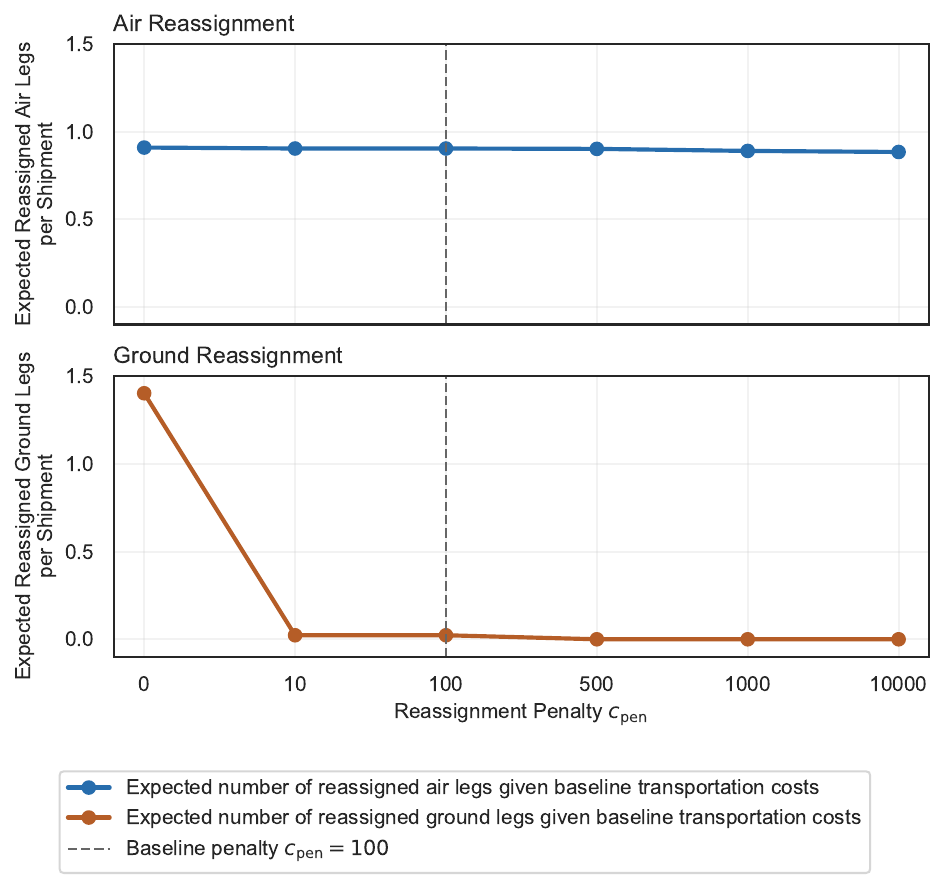}
    \caption{Expected number of reassigned air and ground legs per shipment across the tested incompatibility penalties. Solid lines show results at the baseline transportation costs.
    A full breakdown of the expected number of assignments with respect to each cost parameter combination is shown in Fig.~\ref{fig:gnd-sense-reassn} and Fig.~\ref{fig:air-sense-reassn}.}
    \label{fig:expect-sense-reassn}
\end{figure}

Although the number of assigned legs remained unchanged, the objective value increased with the respective increases in transportation costs and reassignment penalty. The full objective response is shown in Fig.~\ref{fig:objective-sensitivity} in the \ref{app:cost-sense}.
Nonetheless, we observe in the upper portion of Fig.~\ref{fig:expect-sense-reassn} the average number of reassigned air legs decreases minimally, from approximately 0.91 to 0.88. 
This result indicates that the reassignment of air legs is relatively insensitive to changes in the penalty over the tested range, although it does still vary. Specifically, as the penalty increases, the model becomes more conservative, as reflected by a slightly lower number of air leg reassignments across scenarios.

Concerning the average number of ground leg shipments that have been reassigned after recourse, we observe in the lower portion of Fig.~\ref{fig:expect-sense-reassn} a similar result to that for the air case. Specifically, as the reassignment penalty decreases, the number of reassignments increases. Unlike in the air case, however, this variation is more pronounced, indicating that the ground portion of a shipment's assignment is more sensitive to changes in the reassignment penalty.

Nevertheless, ground leg reassignment cannot be viewed independently of air leg reassignment. In general, the model’s structure incentivizes the use of fewer legs to minimize the total reassignment penalty. Consequently, for shipments that must connect by ground to an assigned air leg, changes to the air leg will induce corresponding changes in ground assignments, as the model adjusts the shipment’s complete multimodal route rather than each transportation mode in isolation.

\subsection{Myopic Comparison} \label{ssec:myopic}
We compare our integrated two-stage stochastic formulation with a myopic policy variant that selects initial assignments without accounting for downstream recourse costs. 
This both mirrors the standard practice in the stochastic programming literature of benchmarking a two-stage stochastic solution against its expected-value counterpart to quantify the value of modeling uncertainty explicitly~\citep{birge_introduction_2011}, and the real-world operational practice, where, in a naive case we do not know the downstream impacts prior to initial decisions being made. For both the SAA formulation and the myopic policy, we consider initial routing that is either restricted to the candidate route set or unrestricted across the full network.

\begin{table}[ht]
    \centering
    \begin{tabular}{|l|c|c|}
    \hline
    & \textbf{SAA} & \textbf{Myopic} \\
    \hline
    \textbf{Restricted} & \$2.67\,M & \$2.67\,M \\
    \hline
    \textbf{Unrestricted} & \$2.67\,M & \$3.71\,M \\
    \hline
    \end{tabular}
    \caption{Objective Values for baseline SAA and myopic models. The unrestricted myopic model yields a value that is 39\% higher than the SAA and restricted myopic policies. Under these conditions, restricting the candidate routes brings the myopic solution close to the SAA results, while allowing unrestricted initial routing without accounting for downstream recourse produces substantially higher total costs.}
    \label{tab:myopic-obj}
\end{table}

Critically, as shown in Tab.~\ref{tab:myopic-obj}, both SAA and the restricted myopic optimization results yield objective values approximately $8\%$ lower than the baseline $J_{hist}^{eval}$ estimated in Sec.~\ref{ssec:baseline}. Under the modeled operating conditions, this corresponds to a meaningful reduction in the total cost of assigning shipments and resolving capacity shortfalls. From a decision-support perspective, these results suggest that the optimization framework can identify a more economical set of initial shipment assignments while preserving sufficient flexibility to respond when anticipated capacity is unavailable.

Nonetheless, this result should not be interpreted as evidence of historical inefficiencies. Specifically, the historical shipment assignments may have reflected various latent confounding factors, such as unreported contractual agreements, service priorities, or other operational considerations that are not represented in the model or in the slack-capacity estimation pipeline.

By contrast, we observe that the unrestricted-myopic policy yields an objective value that is approximately $30\%$ above the historical benchmark $J_{hist}^{eval}$.
This indicates that the model, in this case, allows for the selection of the least expensive assignments without adequately controlling for downstream capacity shortfalls, which produce substantially increased recourse costs. 

To obtain these results, we use the baseline parameters defined in Tab.~\ref{tab:baseline-costs} and examine two routing cases: that where the first stage routing decisions with respect to each shipment $s$ are restricted to the feasible set $\{(i,j,m), ...\} \in \mathcal{R}^{feas} \subset \mathcal{E}$, and that which they are not $\{(i,j,m), ...\} \in \mathcal{E}$. Additionally, to capture a wide range of route options, while ensuring tractability, we leverage the second feasible set definition $\mathcal{R}_2^{feas}$ from Sec.~\ref{ssec:net-preproc}. 
Note, for the unrestricted case we modify Eq.~\eqref{eq:accept}, as, if we enforce the feasible route options in the second stage to ensure local tractability, this constraint would be violated failing to produce an optimal solution. Thus, we modify the constraint according to the following:

\begin{align}
    \keepship \le \assnship \accptrv\label{eq:accept3}.
\end{align}

\noindent While we recognize that this change will inherently produce a different result, the primary goal of this brief comparison is to examine the underlying overall difference with regard to how the model handles the coupling. 
Furthermore, we briefly compared the SAA result with versus without the change from Eq.~\eqref{eq:accept} to Eq.~\eqref{eq:accept3}. We observed that the number of reassignments increased with the switch to this constraint, with a negligible reduction in the objective value. Given this marginal reduction in the SAA case, we assume that the results derived from the myopic comparison are reasonably on par with a result derived without the constraint adjustment. 

Beyond the comparison with historical assignments, Tab.~\ref{tab:myopic-obj} also shows how the treatment of downstream recourse and the restriction of initial routing affect total costs.
Between the SAA results and the restricted myopic result, we observe an equivalent objective value. 
We posit that this is due to the fact that applying the near-optimal feasible set in a restricted model limits the decisions available to the myopic solve, bringing its result closer to the SAA results. This can be seen more clearly when examining the unrestricted myopic objective results, which report an objective value that is $39\%$ higher than the SAA and restricted myopic results.

\begin{figure} [htb!]
    \centering
    \includegraphics[width=\linewidth]{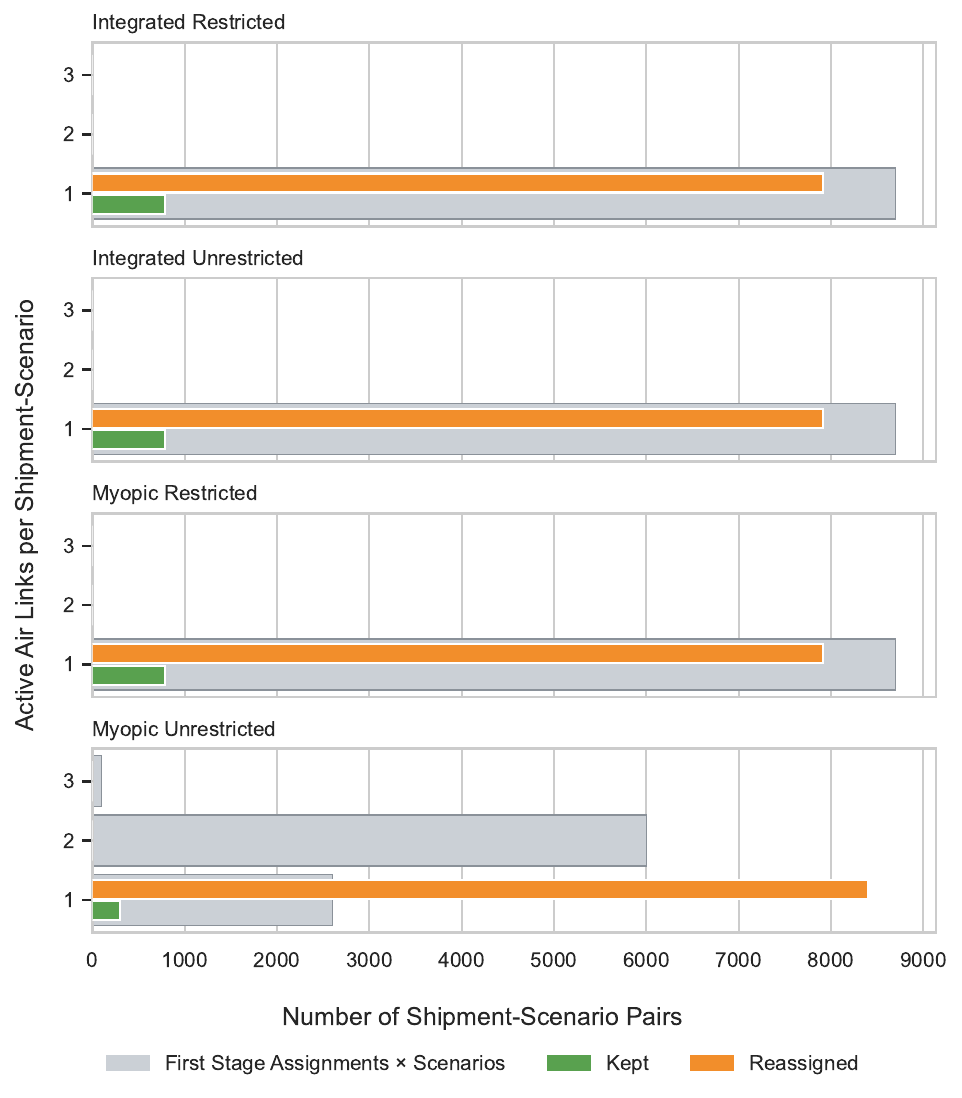}
    \caption{Number of active second-stage (final) air links with respect to model variants. Note the figure is decomposed to visualize the number of kept (green) versus reassigned links (orange).}
    \label{fig:fin-air}
\end{figure}

\begin{figure} [htb!]
    \centering
    \includegraphics[width=\linewidth]{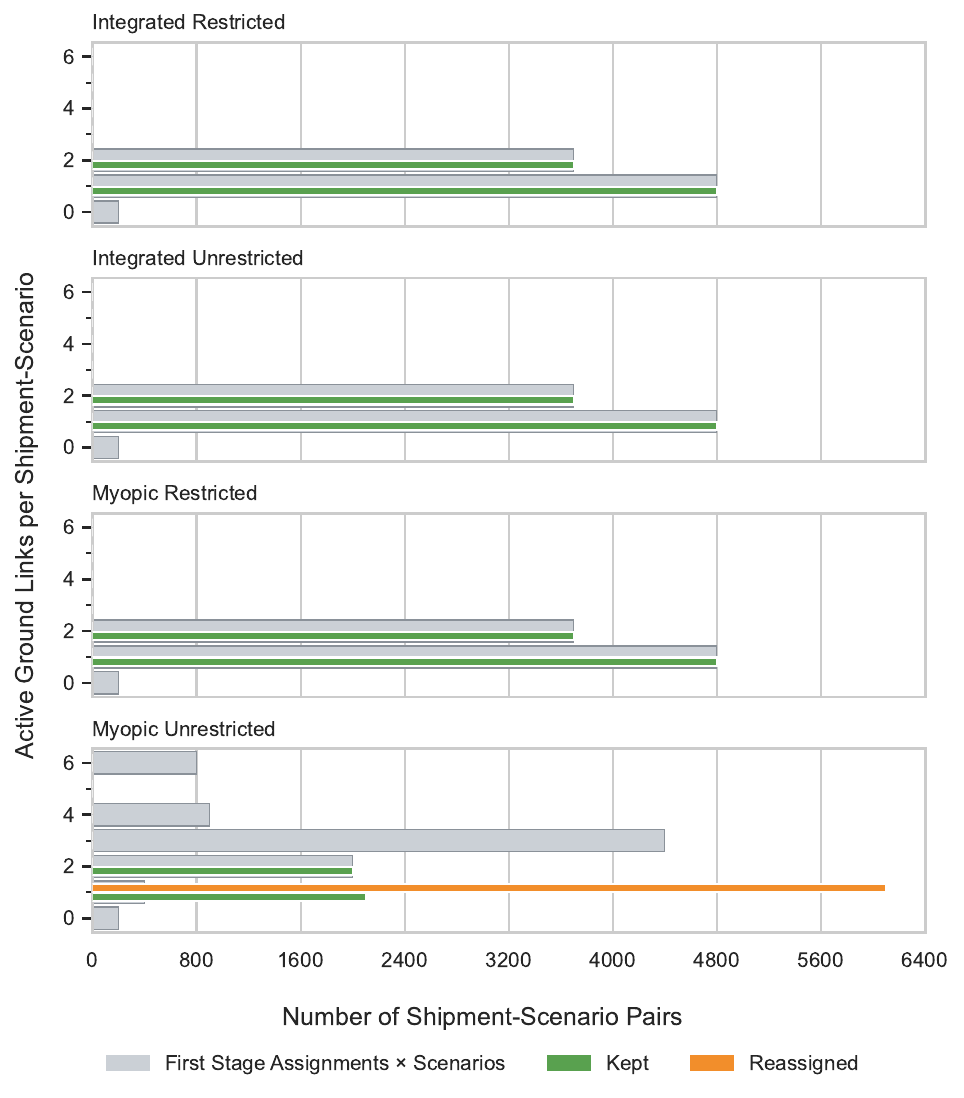}
    \caption{Number of active second-stage (final) ground links with respect to model variants. Note the figure is decomposed to visualize the number of kept (green) versus reassigned links (orange).}
    \label{fig:fin-gnd}
\end{figure}

The final air- and ground-link comparisons support this result, showing how the model variants differ in their retention and reassignment of initial shipment legs, visualized in Figures~\ref{fig:fin-air} and ~\ref{fig:fin-gnd}, respectively. The corresponding first-stage link-count distributions are explicitly provided in \ref{app:myopic}.
Although the restricted SAA selects substantially more first-stage ground legs,
both SAA formulations yield the same final routing structure after recourse. 
The primary observed final-routing difference is with respect to the ground network. The unrestricted SAA model retains its initial ground legs, whereas the restricted SAA model reassigns a small amount.

\begin{figure} [htb!]
    \centering
    \includegraphics[width=\linewidth]{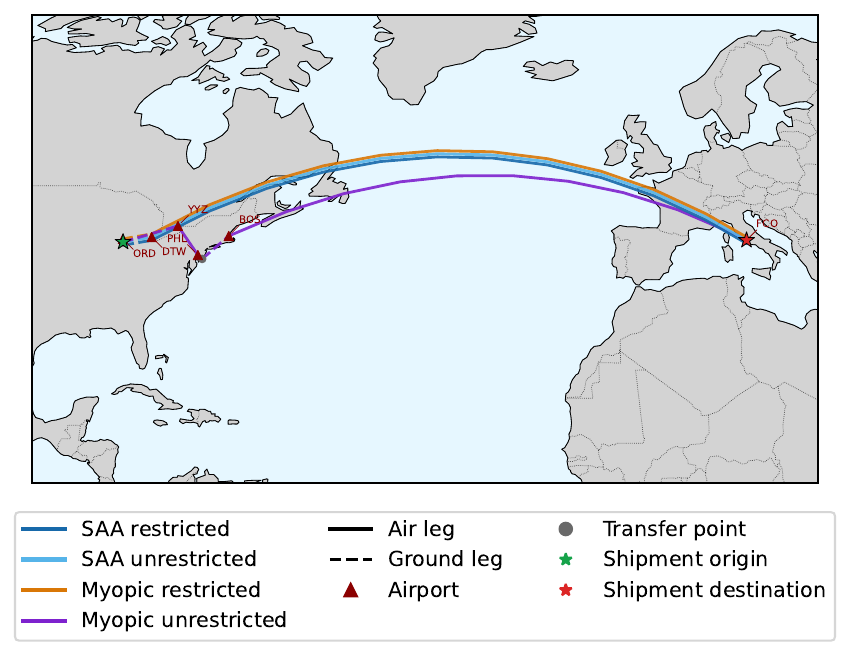}
    \caption{First-stage routing assignments across the SAA and myopic model variants for a selected shipment from the Midwestern United States to Southern Europe. Colors distinguish model variants, while solid and dashed lines indicate air and ground legs, respectively. The unrestricted-myopic assignment includes additional intermediate connections, illustrating the greater initial routing complexity observed in the aggregate link-count comparison.}
    \label{fig:myopic-map}
\end{figure}

With regard to the myopic model, the restricted form has the same first-stage and final link counts as the unrestricted SAA. This agreement supports our observation of identical objective values. By contrast, the unrestricted myopic model selects a more complex initial plan. Specifically, it selects a higher number of ground legs and air legs per shipment.
While the final routing still converges to an average of one air in addition to between one and two ground legs per shipment, it exhibits a much higher number of reassignments as seen in Figures~\ref{fig:fin-air} and \ref{fig:fin-gnd}. This greater recourse dependence is consistent with its substantially higher objective value. 

This distinction is further shown in Fig.~\ref{fig:myopic-map}, which visualizes the first-stage assignments for a selected shipment across the four model variants. 
We observe that both SAA formulations and the restricted-myopic policy select relatively direct routes, whereas the unrestricted-myopic policy introduces additional intermediate, albeit initially cost effective, connections.
However, these additional connections also increase the dependencies between the air and ground portions of a shipment's route, where an infeasible air leg may require corresponding adjustments to multiple ground legs. This illustrates how the increased routing complexity of the unrestricted-myopic policy may expose shipments to a greater degree of downstream recourse. When considered alongside the aggregate reassignment results and the higher objective value reported in Tab.~\ref{tab:myopic-obj}, we observe that the potential savings associated with initially less expensive assignments are ultimately offset by the increased costs of downstream reassignment.
Taken together, these results suggest that operational robustness arises from selecting initial assignments that both limit exposure to capacity shortfalls and remain economical to revise when said shortfalls do occur.

\section{Concluding Remarks} \label{sec:conclude}
In this work, we presented a predict-then-optimize framework to identify operationally robust, low-cost regimes for humanitarian airlift assignments.
We combined public air carrier data with sparse, positive-only humanitarian shipment records through a simulation-based inference procedure to learn the distribution of available slack capacity. These learned distributions were then incorporated into a two-stage multimodal stochastic optimization model to determine initial shipment assignments and recourse decisions under capacity uncertainty.

The computational analysis presented in Sec.~\ref{ssec:sensitivity} provides numerous insights concerning the structure and sensitivity of these decisions. In particular, to ensure local tractability we explored the impact of reducing the number of candidate routes available to the optimizer. We identified that increasing the size of this set initially produced a $3\%$ improvement in the objective value, before quickly plateauing. This suggests that a relatively compact set can meaningfully capture effective routing opportunities in the studied network with minimal computational bottleneck.

Considering the impact of varied transportation and penalty costs, we identified that the model generally converges to a consistent number of assigned ground and air legs. That being said, the total estimated cost increased with respect to increasing transportation costs, while lower reassignment penalties incentivized the model to rely more heavily on recourse opportunities. Furthermore, ground leg reassignments were more sensitive to changes in the reassignment penalty, indicating a strong coupling between air service selection and the ground connections needed to complete a shipment's route. From an operational standpoint, these results indicate that changes in cost assumptions can affect the burden of revising a shipment plan even when its aggregate routing structure remains stable. Nonetheless, this stability is dependent on the network and routing constraints, which presently favor direct airport access and limit the alternatives available to the model.

Lastly, we compared our two-stage stochastic formulation against a baseline myopic policy to understand the impact of considering potential downstream realizations. The stochastic formulations, in addition to a myopic policy where the initial decisions were restricted to the compact feasible set, produced an $8\%$ improvement in the objective value over the historical benchmark. Conversely, the unrestricted myopic policy yielded a $39\%$ increase in the objective value relative to the integrated, stochastic formulations---demonstrating the operational cost implications of failing to consider potential downstream scenarios. As the restricted myopic policy performed comparably to the integrated stochastic formulation, these improvements reflect how the model both interprets the structure of the candidate route set and effectively handles downstream recourse. Ultimately, the results of our analysis connect operational robustness to the handling of uncertainty by optimally selecting initial routings that minimize downstream recourse. Our proposed framework therefore supports both shipment planning and the assessment of how routing restrictions, transportation costs, and reassignment penalties influence the operational consequences of slack-capacity uncertainty.

\subsection{Limitations and Future Work}
Despite the insights provided by the proposed framework, some limitations remain that warrant further investigation. Specifically, we identify three primary areas for future development: improving the representation of individual air carriers and their available capacities, incorporating temporal considerations to better evaluate the operational feasibility of multimodal routing decisions, and addressing the underlying data limitations that influence the estimation of slack capacity along with their subsequent optimization results.

First, regarding carrier representation, the presented model allows a shipment to be reassigned to the same leg despite insufficient initial slack capacity. This design choice was made to accommodate the consolidation of individual carriers into a \textit{typical carrier} while also reflecting the operational reality that multiple carriers often serve the same route.
Thus, although one carrier may lack sufficient capacity, the shipment could potentially be accommodated by another carrier operating the same leg. Nevertheless, this assumption may unintentionally incentivize the model to retain or repeatedly select certain legs without adequately representing the carrier-level capacity limitations that would govern such decisions in practice. Future work could address this limitation by explicitly modeling multiple carriers, each with individualized capacities and, where appropriate, carrier-specific transportation costs. That being said, care must be taken when introducing this additional level of detail given the limited availability of carrier-level shipment and slack-capacity data.

With respect to temporal feasibility, the stochastic optimization model presented in Sec.~\ref{ssec:desc-mod} included the constraints Eq.~\eqref{eq:first-leg} and Eq.~\eqref{eq:last-leg} to enforce more direct routing. 
Although these constraints successfully limit unnecessarily complex routes, they inherently exclude potentially valuable multihop solutions. Evaluating the operational feasibility of such solutions requires an explicit representation of time. This is due to the fact that each additional leg introduces scheduling dependencies, such as connection and handling times.
As the current static network does not capture these temporal considerations, the direct-routing constraints serve as a proxy for excluding multihop assignments that may be impractical in reality.
Future work could instead represent these factors directly through a time-expanded network, allowing the model to distinguish between feasible and infeasible multihop solutions while accounting for varied departure schedules, transfer times, and delivery deadlines. Such an extension is particularly relevant in this domain, as humanitarian shipments are highly time sensitive, where small delays may substantially affect the value of a routing decision.

Lastly, the structure of the proposed framework was driven primarily by the lack of sufficient data to support a more traditional data-driven methodology. In particular, limited observations of realized carrier capacities and shipment assignments restrict the extent to which capacity uncertainty and carrier behavior can be estimated directly. Nonetheless, our results demonstrate that simulation-based inference can be combined with stochastic optimization to support multimodal shipment planning under capacity uncertainty. The framework provides a structured means of representing latent slack capacity, evaluating the robustness of initial assignments, and identifying the conditions under which recourse becomes necessary. Should more detailed shipment- and carrier-specific data become available, the proposed approach could be extended to capture greater operational heterogeneity, reduce reliance on simplifying assumptions, and produce more realistic assignment and recourse decisions.

\clearpage
\appendix
\section{Non-Scaled Initial Slack Estimation Plot}
\begin{figure} [htb!]
    \centering
    \includegraphics[width=\linewidth]{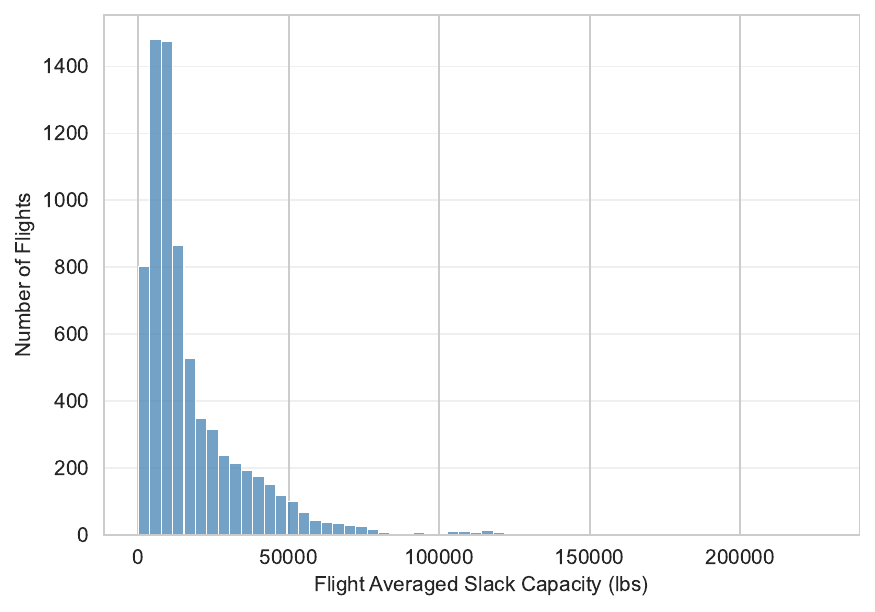}
    \caption{Distribution of estimated flight-averaged payload slack capacity derived from T-100. The histogram aggregates samples from flight-specific truncated normal models, with slack capacity expressed in pounds. The resulting distribution is right-skewed, with most flights concentrated at lower slack capacities.}
    \label{fig:truncated-slack}
\end{figure}

\clearpage
\section{Comparison of Distance-Based and Cost-Weighted Routes} \label{app:map}

\begin{figure} [htb!]
    \centering
    \includegraphics[width=\linewidth]{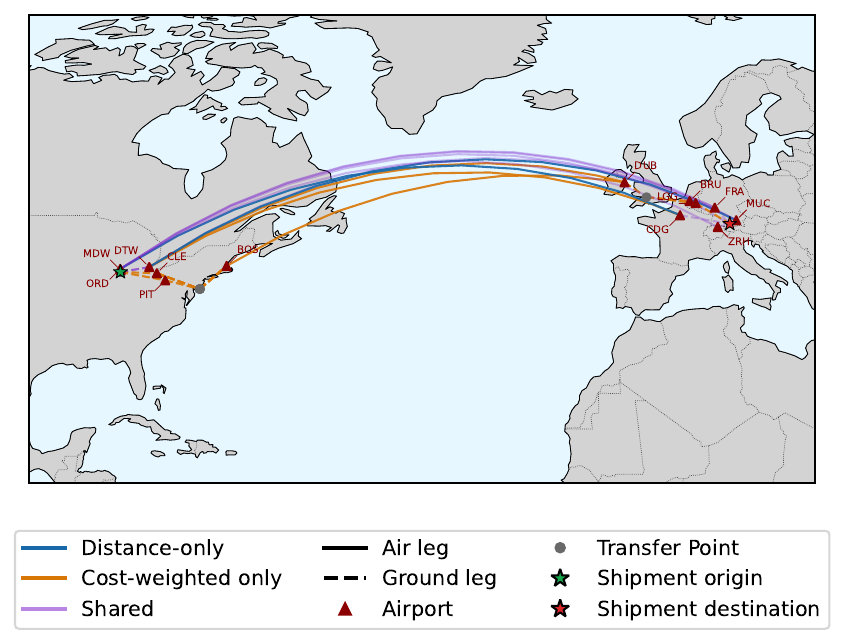}
    \caption{Set of feasible paths given $k_2=5$ for a sample shipment traversing from the Midwestern United States to Central Europe. Here, we observe that the distance-based shortest paths (blue) are relatively direct, minimizing the total number of hops. Conversely, cost-weighted shortest paths (orange) incorporate a higher total number of hops.}
    \label{fig:k-sample-routes}
\end{figure}

Due to the structure of the cost definitions we know that for each shipment $s$, $|r_{2,s}| \ge |r_{1,s}|$ and that $\mathcal{R}_{2,s}^{feas} \ne \mathcal{R}_{1,s}^{feas}$. We observe that the total number of hops in the distinct cost-weighted feasible routes is greater than the distance based routes (visualized in Fig.~\ref{fig:k-sample-routes}). 
As the model is inherently cost-driven, one might expect the total number of air and ground legs selected by the optimization model to vary both with respect to $k$ and the feasible set of routes available to the optimizer $\mathcal{R}_{2,s}^{feas}$ or $ \mathcal{R}_{1,s}^{feas}$.
That being said, we find that such does not vary with respect to either $k$ or the set of feasible routes available, indicating that the model inherently converges to select the shortest available paths.

\section{Additional Cost Sensitivity Plots}
\label{app:cost-sense}
\begin{figure} [htb!]
    \centering
    \includegraphics[width=\linewidth]{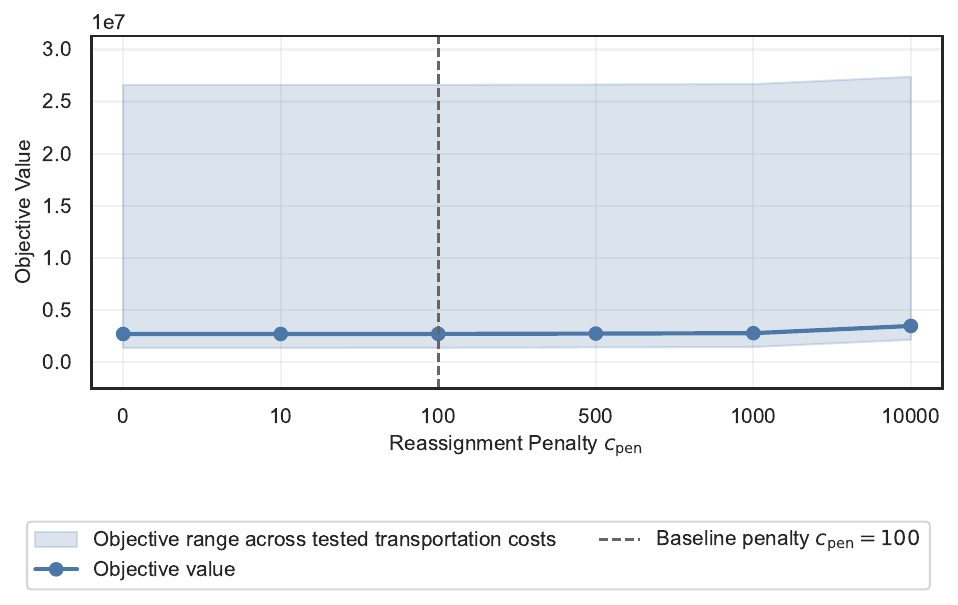}
    \caption{Objective value across the tested incompatibility penalties. The solid line shows results at the baseline transportation costs, while the shaded band shows the minimum and maximum across the 16 available transportation cost combinations.}
    \label{fig:objective-sensitivity}
\end{figure}

Figure~\ref{fig:objective-sensitivity} shows that the objective value strictly increases with both mode and penalty costs. This result is particularly interesting when considered alongside the assignment results, as it indicates that the model maintains assignment- and distance-minimizing routes despite increases in the cost of one mode relative to another. In other words, the model continues to avoid complex, multi-hop assignments, reinforcing our earlier observation that it favors fewer legs to minimize the reassignment penalty.

\begin{figure} [htb!]
    \centering
    \includegraphics[width=\linewidth]{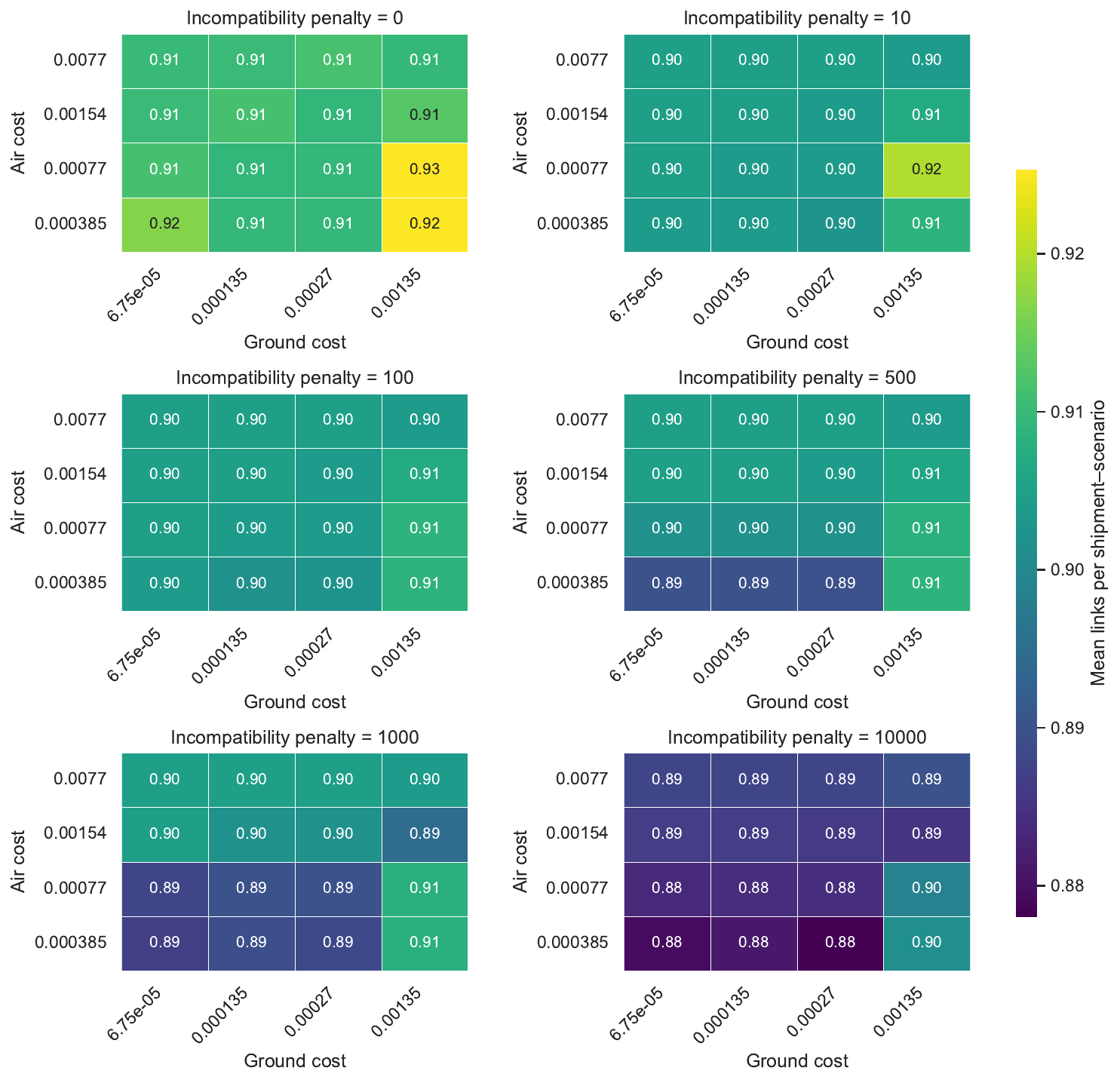}
    \caption{Sensitivity analysis result representing the number of reassigned air legs with respect to the varied parameters.}
    \label{fig:air-sense-reassn}
\end{figure}

\begin{figure} [htb!]
    \centering
    \includegraphics[width=\linewidth]{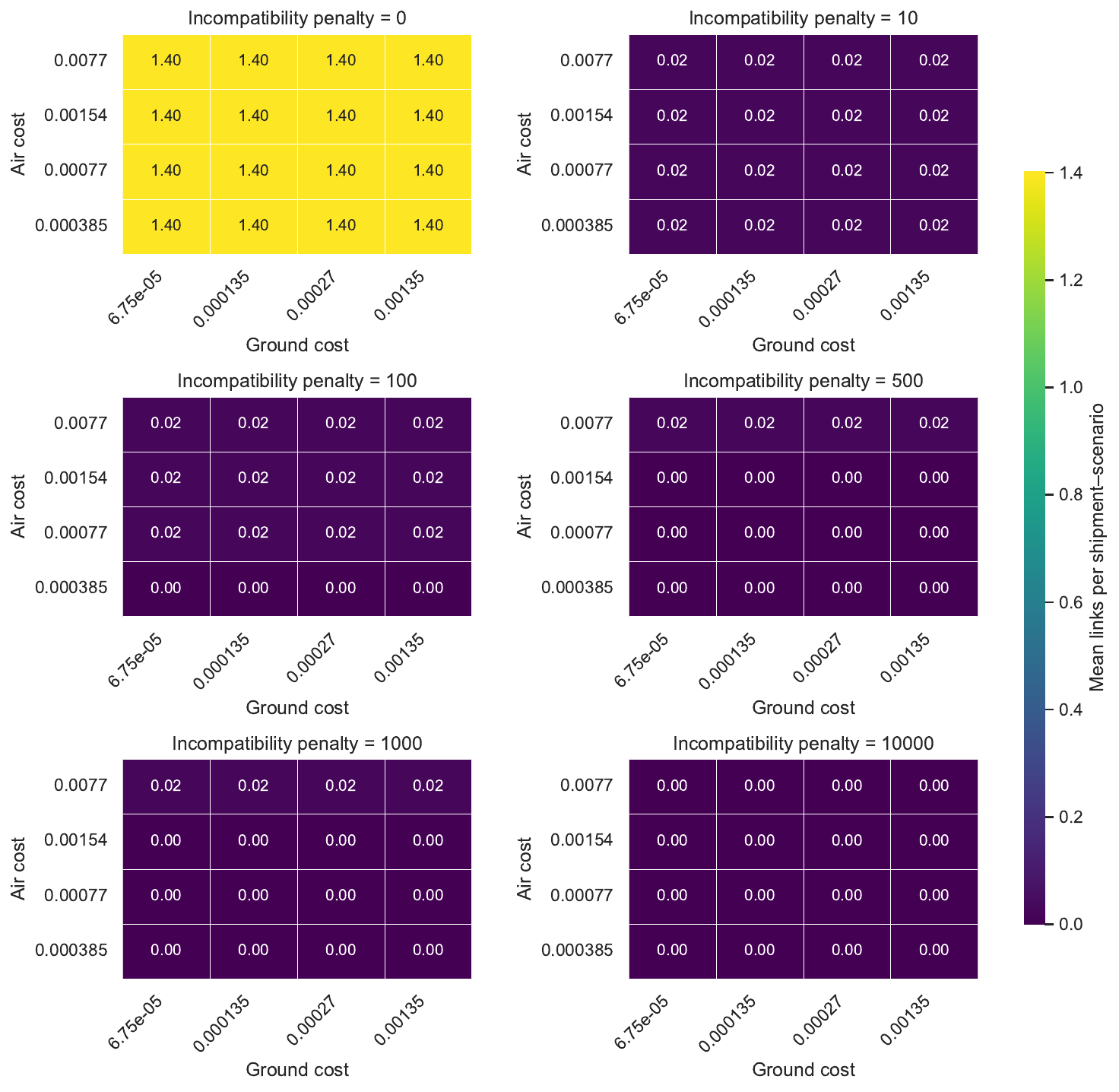}
    \caption{Sensitivity analysis result representing the number of reassigned ground legs with respect to the varied parameters.}
    \label{fig:gnd-sense-reassn}
\end{figure}

\begin{figure} [htb!]
    \centering
    \includegraphics[width=\linewidth]{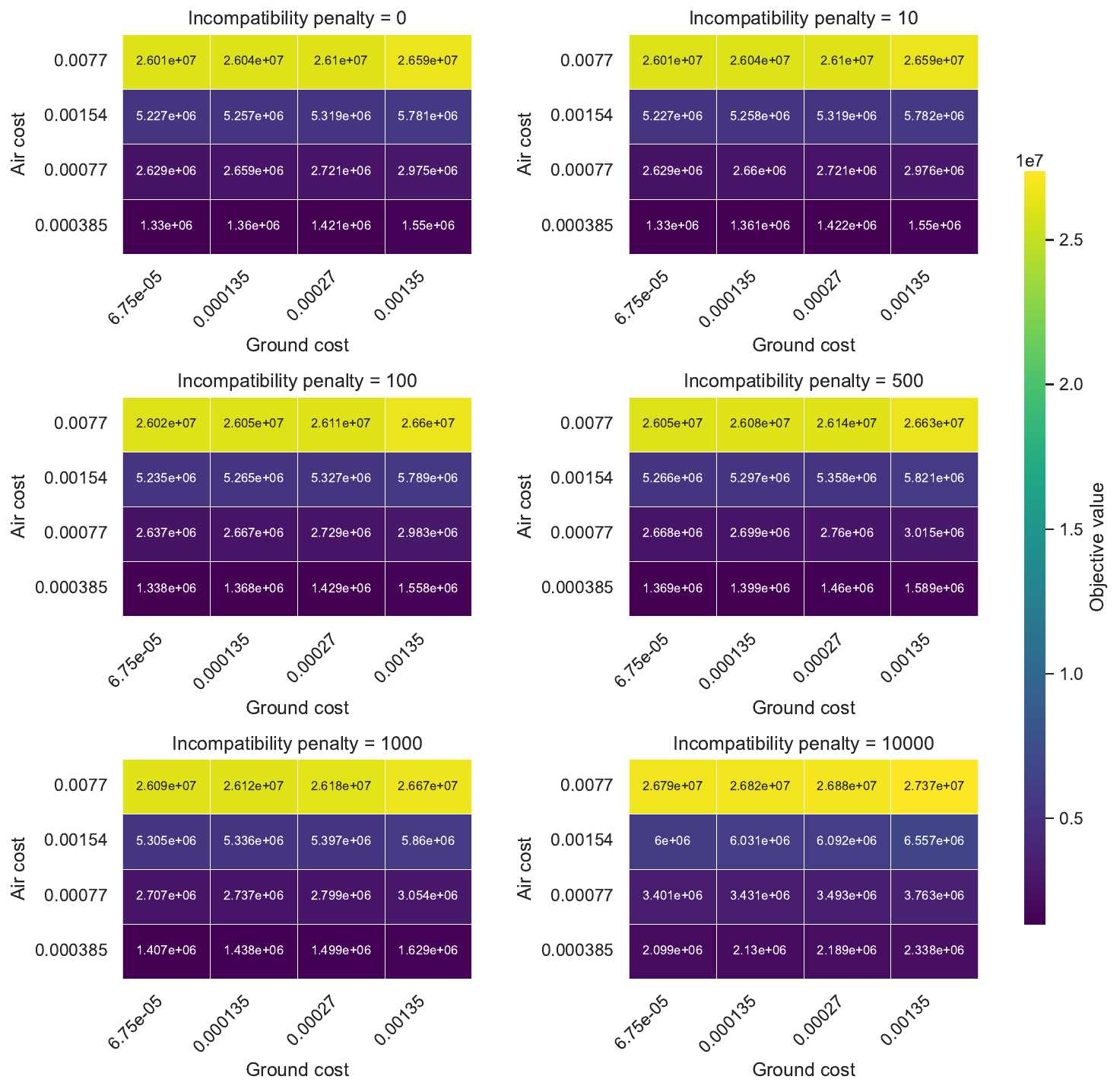}
    \caption{Sensitivity analysis result representing the objective value with respect to the varied parameters.}
    \label{fig:obj-sense}
\end{figure}

\clearpage
\section{Augmented Negatives Sensitivity} \label{app:aug-sense}
To understand the impact of the synthetic near-miss cases introduced in Sec.~\ref{ssec:sim-obs-struct}, we conduct a sensitivity analysis with respect to $w_d$ and introduce an alternative, multiplicative formulation. Let $\bar{z}_f = \mathbb{E}\left[z_f^*\right]$ denote the nominal slack used to augment observed flight $f$. Whereas the original formulation assigns synthetic negative weights as $w_f^{\mathrm{aug}}=\bar{z}_f-w_d$, the alternative uses:

\begin{equation}
    w_f^{\mathrm{aug}}=\alpha_d\bar{z}_f,
    \qquad \alpha_d\in[0,1].
    \label{eq:augmented-negative-multiplicative}
\end{equation}

The synthetic observations preserve the corresponding flight features and receive a failure label. The additive formulation places these observations a fixed weight below nominal slack, whereas the multiplicative formulation places them a fixed proportion below nominal slack. Larger $w_d$ or smaller $\alpha_d$ therefore assign failure labels to lighter shipments. In this analysis, synthetic negative weights are permitted to fall below historical successful shipment weights.

\begin{table}[!htbp]
    \centering
    \small
    \begin{tabular}{|l|r|r|r|r|r|}
        \hline
        & & \multicolumn{2}{c|}{Air}
          & \multicolumn{2}{c|}{Ground} \\
        \cline{3-6}
        Setting & Objective & Kept & Reassigned & Kept & Reassigned \\
        \hline
        $w_d = 100$  & \$2.663 M
        & 52.34\% & 47.66\%
        & 97.70\% & 0.00\% \\
        $w_d = 500$  & \$2.668 M
        & 4.09\% & 95.91\%
        & 97.70\% & 0.00\% \\
        $w_d = 1000$ & \$2.663 M
        & 60.62\% & 39.38\%
        & 97.70\% & 0.00\% \\
        $w_d = 2000$ & \$2.661 M
        & 76.46\% & 23.54\%
        & 97.70\% & 0.00\% \\
        \hline
        $\alpha_d = 0.75$ & \$2.664 M
        & 42.71\% & 57.29\%
        & 97.70\% & 0.00\% \\
        $\alpha_d = 0.80$ & \$2.666 M
        & 17.22\% & 82.78\%
        & 97.70\% & 0.00\% \\
        $\alpha_d = 0.90$ & \$2.663 M
        & 60.75\% & 39.25\%
        & 97.70\% & 0.00\% \\
        \hline
    \end{tabular}
    \caption{Sensitivity to synthetic negative generation at baseline costs. Entries report the scenario-averaged percentage across all shipments with at least one kept or reassigned leg of the indicated mode. Objective values are expressed in millions of dollars.}
    \label{tab:augmented-negative-sensitivity}
\end{table}

We perform separate sweeps over $w_d\in\{100,500,1000,2000\}$~lbs and $\alpha_d\in\{0.75,0.80,0.90\}$. Each setting uses $n_{sim} = 1e5$ training simulations and $1e3$ posterior draws. We then solve the integrated two-stage sample average approximation model using the posterior mean coefficients from each fit. The optimization instances share the same baseline set of shipments, network configuration, and candidate routes, across $|\Omega| = 100$ equally likely scenarios. Air and ground transportation cost coefficients, along with the reassignment penalty, are drawn from Tab.~\ref{tab:baseline-costs}, representing the baseline cost values. Nominal-slack samples and the random quantiles used to generate Gamma draw-downs $\epsilon_f$ are shared across settings.

Table~\ref{tab:augmented-negative-sensitivity} shows that resulting total costs are comparatively insensitive to the tested augmentation settings, despite substantial differences in air reassignment. Using the integer forms of the objective values, the maximum cost spread is 0.237\% of the minimum objective in the additive sweep and 0.142\% in the multiplicative sweep. By contrast, the expected percentage of shipments with an air reassignment ranges from 23.54\% to 95.91\% and from 39.25\% to 82.78\%, respectively. That being said, neither sweep yields a monotonic response.

These differences reflect results previously discussed in Sec.~\ref{ssec:myopic} and illustrated in Fig.~\ref{fig:fin-air}. Specifically, each affected shipment has one reassigned air leg, such that the observed variation concerns the prevalence of reassignment rather than additional legs per affected shipment. As observed previously for the SAA case in Fig.~\ref{fig:fin-gnd}, ground assignments remain unchanged in this analysis. Thus, the tested augmentation choices substantially affect reliance on air recourse while preserving aggregate leg counts and producing only marginal differences in the total cost.

Overall, these observations suggest that the tested augmentation settings have a limited impact on total expected costs, despite producing substantial variation in air reassignment frequency. From an operational standpoint, this distinction highlights that stability in aggregate costs does not necessarily directly translate to stability in the coordination and reassignment burden faced by humanitarian logistics coordinators. Thus, while the proposed framework produces comparatively consistent cost outcomes, the resulting recourse decisions remain relatively sensitive to assumptions concerning latent operational slack capacity.

\clearpage
\section{Additional Myopic Analysis Plots}
\label{app:myopic}
\begin{figure} [htb!]
    \centering
    \includegraphics[width=\linewidth]{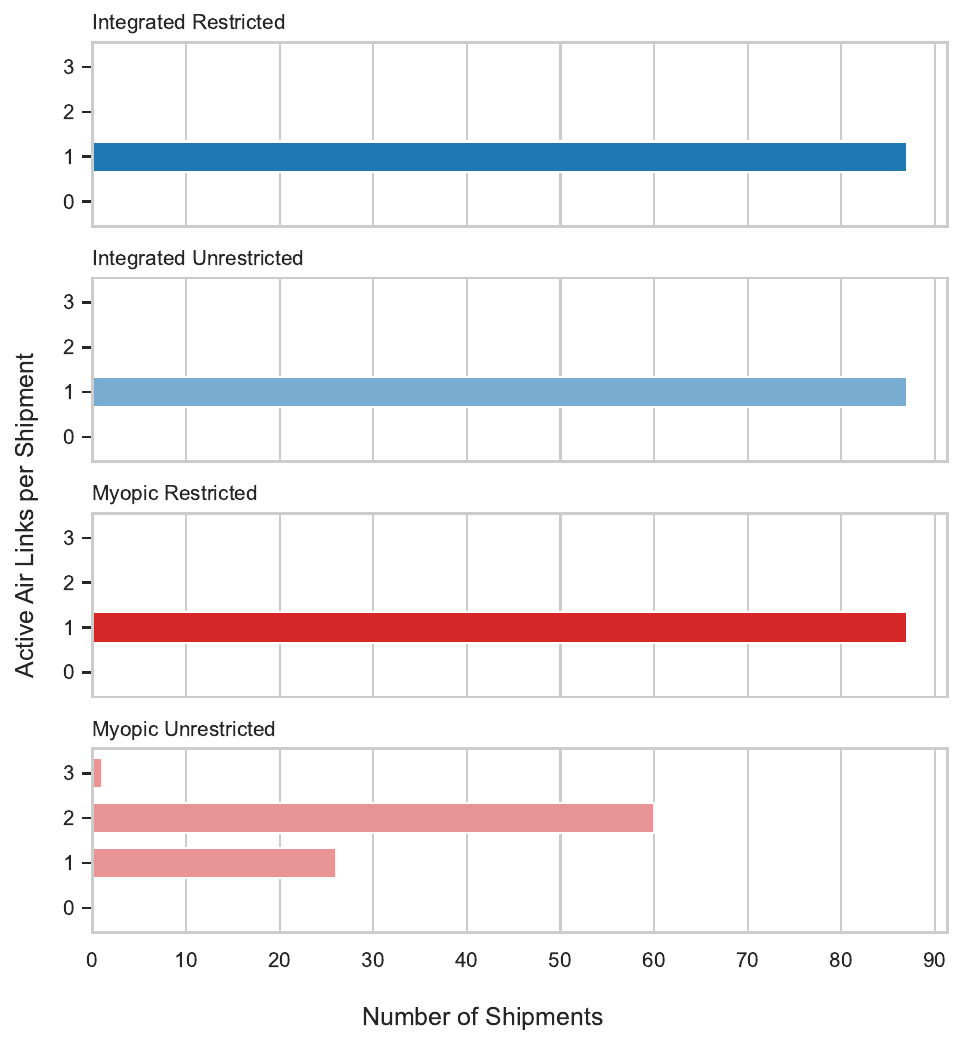}
    \caption{Number of active first-stage air links with respect to model variants.}
    \label{fig:first-air}
\end{figure}

\begin{figure} [htb!]
    \centering
    \includegraphics[width=\linewidth]{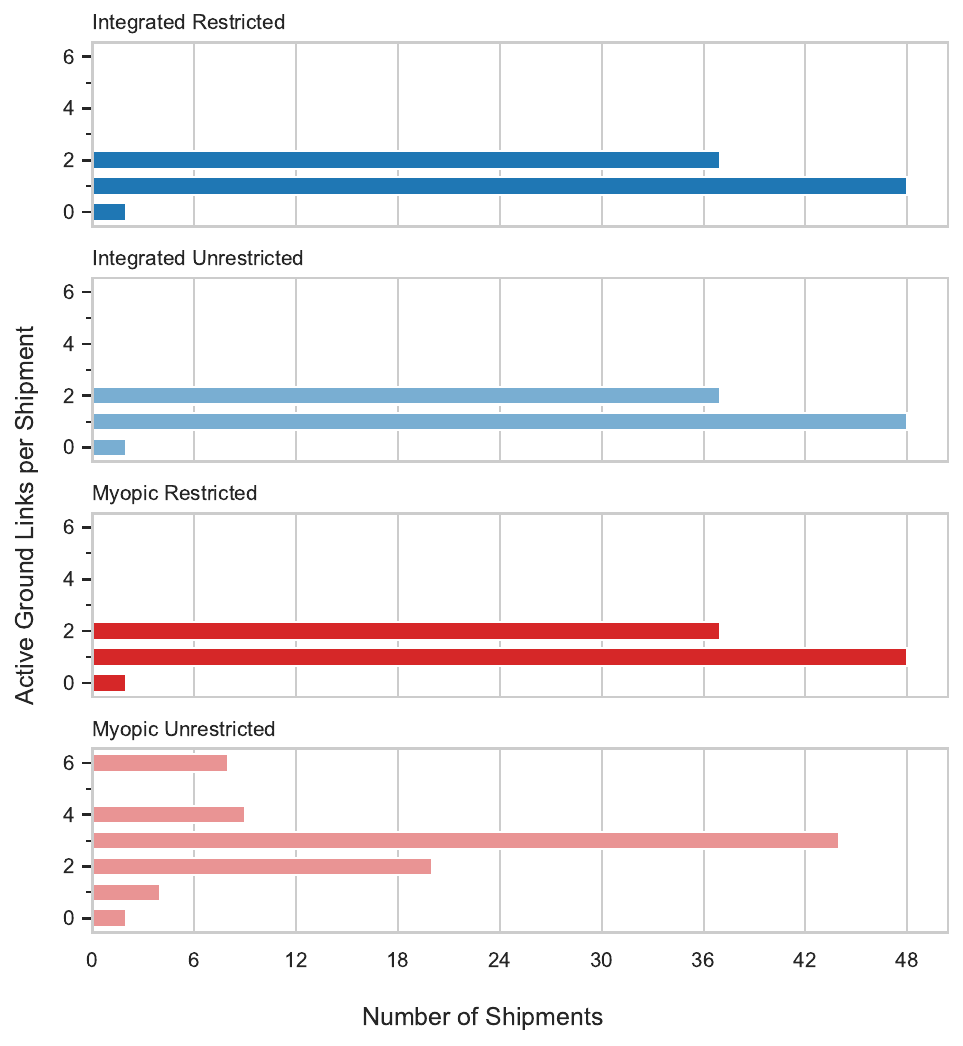}
    \caption{Number of active first-stage ground links with respect to model variants.}
    \label{fig:first-gnd}
\end{figure}

\clearpage

\section*{CRediT authorship contribution statement}
\textbf{Micah M. Borrero:}  Conceptualization, Methodology, Software, Formal Analysis, Investigation, Visualization, Writing – Original Draft. \textbf{Shraddha Rana:} Conceptualization, Supervision, Writing – Review \& Editing. \textbf{Max Z. Li:} Conceptualization, Supervision, Writing – Review \& Editing.

\section*{Declaration of competing interest}
The authors declare that they have no known competing financial interests or personal relationships that could have appeared to influence the work reported in this paper.

\section*{Acknowledgments}
Micah Borrero is supported by the National Science Foundation Graduate Research Fellowship Program under Grant No. DGE-2241144. Any opinions, findings, conclusions or recommendations expressed in this material are those of the author(s) and do not necessarily reflect the views of the National Science Foundation. 

This research was supported in part through computational resources and services provided by Advanced Research Computing at the University of Michigan, Ann Arbor.

The authors additionally thank Bharadwaj Eswaran for his contributions and assistance during the initial analysis of the provided data, as well as Brigid McKeon for their insightful discussions and constructive feedback throughout the development of this work.

\clearpage
\bibliographystyle{elsarticle-harv} 
\bibliography{references}

\end{document}